\documentclass[11pt,a4paper]{article}

\usepackage[utf8]{inputenc}
\usepackage[T1]{fontenc}
\usepackage[english]{babel}
\usepackage{amsmath,amssymb,amsthm}
\usepackage{graphicx}
\usepackage{geometry}
\usepackage{algorithm}
\usepackage{algorithmic}
\usepackage{booktabs}
\usepackage{float}
\usepackage{cite}
\usepackage{hyperref}
\theoremstyle{plain}
\newtheorem{theorem}{Theorem}
\newtheorem{lemma}{Lemma}
\newtheorem{corollary}{Corollary}
\newtheorem{proposition}{Proposition}
\theoremstyle{definition}

\newtheorem{remark}{Remark}

\title{\textbf{Scalable Quasi-Newton Hypodifferential Descent for High-Dimensional Strongly Convex Minimax Optimization}}
\author{Majid E. Abbasov\thanks{St. Petersburg State University, SPbSU, 7/9 Universitetskaya nab., St. Petersburg, 199034 Russia (\texttt{m.abbasov@spbu.ru}, \texttt{abbasov.majid@gmail.com}, ORCID: 0000-0003-1484-4733).}}
\date{}

\begin{document}
\maketitle

\begin{abstract}
High-dimensional finite minimax optimization of $s$ strongly convex smooth functions in $\mathbb{R}^n$ poses a trade-off when $n \gg s$. First-order and prox-linear schemes use only gradients and $s$-dimensional simplex subproblems, converging linearly at a rate governed by $L/m$. Epigraphic sequential quadratic programming (SQP) is superlinear but solves $(n{+}1)$-dimensional subproblems per step, while black-box nonsmooth quasi-Newton methods risk curvature breakdown across kinks. We propose \emph{Quasi-Newton Hypodifferential Descent} (QN-HDD), a variable-metric method in the lifted hypodifferential space, matrix-free in its limited-memory form, combining the low subproblem cost of first-order schemes with quasi-Newton acceleration (superlinear for dense BFGS under stated conditions, rapid for limited memory). Using only component values and gradients (or lagged Hessians), each iteration solves one $s$-dimensional simplex quadratic program, performs Armijo backtracking on the nonsmooth objective, and requires no penalty parameters, subspace decomposition, or knowledge of problem constants or $f^*$. Freezing optimal simplex weights yields secant pairs along a smooth strongly convex Lagrangian surrogate, guaranteeing strict curvature positivity across kinks. Under regularity, strict complementarity, and spectral and trajectory conditions, we prove global Armijo convergence (unconditionally for L-BFGS), local superlinear convergence for dense BFGS with summable errors, and local two-step quadratic convergence for lagged Hessians. On an ill-conditioned benchmark ($n = 1000$), L-BFGS QN-HDD cuts iterations by over $14\times$, operations by $4.4\times$, and runtime by $10\times$ versus prox-linear, at over $50\times$ lower per-step runtime than SQP; it also remains effective without strong convexity ($m = 0$).
\end{abstract}



\section{Introduction and Preliminaries}\label{sec:intro}

Consider the unconstrained finite minimax optimization problem
\begin{equation}\label{eq:prob}
\min_{x \in \mathbb{R}^n} f(x), \qquad f(x) = \max_{i \in I} f_i(x), \qquad I = \{1, 2, \dots, s\},
\end{equation}
where each component $f_i : \mathbb{R}^n \to \mathbb{R}$, $i \in I$, is $m$-strongly convex and $L$-smooth, $0 < m \le L$. Let $x^*$ denote the unique global minimizer of $f$ with optimal value $f^* = f(x^*)$, and define the optimality gap $\Delta(x) = f(x) - f^*$ with $\Delta_k = \Delta(x^k)$. Even when all components $f_i$ are smooth and strongly convex, $f(x)$ exhibits non-differentiable kinks wherever multiple active components attain the maximum simultaneously.

\subsection{Positioning Within Constructive Nonsmooth Analysis and Contributions}

Within constructive nonsmooth analysis~\cite{DemyanovRubinov1995}, local first-order approximations of nonsmooth functions are systematically constructed through quasidifferentials, exhausters, codifferentials, and coexhausters~\cite{Demyanov1999, Demyanov2012, Abbasov2017, AbbasovDemyanov2013, AbbasovDemyanov2013_coexh}. Classical directional derivative models---such as Clarke subdifferentials, Demyanov--Rubinov quasidifferentials, and exhausters---are built from positively homogeneous approximations in $\mathbb{R}^n$; consequently, their set-valued mappings are generally discontinuous in the Hausdorff metric, which can cause first-order descent methods to jam near non-differentiable kinks~\cite{DemyanovMalozemov1974}. To overcome this discontinuity, constructive nonsmooth analysis introduces nonhomogeneous approximations of the function increment $f(x + \Delta) - f(x)$ in the lifted space $\mathbb{R} \times \mathbb{R}^n$, leading to hypodifferentials and codifferentials~\cite{DemyanovRubinov1995} as well as upper and lower coexhausters~\cite{AbbasovDemyanov2013_coexh,Abbasov2012}. Crucially, this lifted representation singles out broad classes of structured nonsmooth functions for which the hypodifferential and coexhauster mappings are continuous in the Hausdorff metric, preventing jamming and enabling globally convergent descent schemes~\cite{Abbasov2012, Dolgopolik2018COAP, Dolgopolik2025Hypo}.

In~\cite{Abbasov2026Hypo}, we established that classical constant-step hypodifferential descent (HDD) exhibits a two-phase behavior separated by $\Delta_k = m$: global linear convergence when $\Delta_k \ge m$, followed by a tight $\mathcal{O}(1/k)$ sublinear rate when $\Delta_k < m$, and showed that scaling the value-gap coordinate $a_i(x) = f_i(x) - f(x)$ restores $\mathcal{O}(\ln(1/\varepsilon))$ linear complexity under the oracle schedule $\mu_k = \sqrt{\frac{3m}{2\Delta_k}}$. Yet existing methods for~\eqref{eq:prob} remain constrained by fundamental trade-offs: classical minimax linearization~\cite{Pshenichnyi1971, Polak1997}, prox-linear~\cite{DrusvyatskiyLewis2018, Nesterov2018Book}, and proximal bundle schemes~\cite{Kiwiel1990, HiriartUrrutyLemarechal1993} are limited to linear convergence governed by $L/m$; Nesterov's smoothing~\cite{Nesterov2005, BeckTeboulle2012, Devolder2012} suffers from $\mathcal{O}(1/\varepsilon)$ Lipschitz inflation or an approximation floor; black-box nonsmooth BFGS~\cite{NocedalWright2006, Powell1978, LewisOverton2013} experiences curvature degeneracy and, on nonconvex objectives, even convergence to non-Clarke-stationary points across kinks~\cite{Lai2026}; Gradient Sampling~\cite{BurkeLewisOverton2005, CurtisQue2015} and bundle-Newton methods~\cite{LuksanVlcek1998} incur $\mathcal{O}(n)$ oracle calls or growing cutting-plane models; $\mathcal{VU}$-algorithms~\cite{LemarechalOustrySagastizabal2000, MifflinSagastizabal2005} require explicit subspace tracking; and minimax SQP~\cite{Han1981, MurrayOverton1980} relies on exact penalty merit functions prone to the Maratos effect~\cite{Maratos1978}.

In this paper, we introduce \emph{Quasi-Newton Hypodifferential Descent} (QN-HDD), bridging constructive nonsmooth analysis and variable-metric second-order optimization to achieve superlinear and two-step quadratic convergence across nonsmooth kinks without space decomposition, penalty merit functions, or prior knowledge of problem constants. Our main contributions are summarized as follows:
\begin{itemize}
           \item \textbf{$f^*$-Free Restarted Scaled HDD and Conditioning Threshold (Section~\ref{sec:restarted_hdd}):} In the Euclidean metric, we eliminate the dependence on the unknown optimal value $f^*$ in~\cite{Abbasov2026Hypo} via a certified geometric restarting schedule $\mu_j = 2^{j/2}$, proving $\mathcal{O}(\ln(1/\varepsilon))$ linear complexity down to the explicit conditioning threshold $\varepsilon \ge m^2 / L$ while pinpointing where the certified linear rate degrades thereafter.
    \item \textbf{Frozen-Weight Variable-Metric Framework (Section~\ref{sec:vm_hdd}):} Equipping the lifted space $\mathbb{R} \times \mathbb{R}^n$ with a variable metric combining value-gap scaling $\mu_k$ and a positive-definite inverse-Hessian approximation $H_k$, we freeze the optimal simplex multipliers $\lambda^{(k)}$ from the hypodifferential projection to form secant pairs along the smooth Lagrangian surrogate $\mathcal{L}_k(x) = \sum_{i \in I}\lambda_i^{(k)} f_i(x)$. This decouples active-set transitions from curvature estimation, guaranteeing strict curvature positivity $\langle y_k, s_k \rangle \ge m \|s_k\|^2 > 0$ across arbitrary kinks without Wolfe curvature searches, Powell damping, $\mathcal{VU}$-decompositions, or penalty parameters.
        \item \textbf{Problem-Parameter-Free Global, Superlinear, and Two-Step Quadratic Convergence (Theorem~\ref{thm:vm_conv}):} Using direct Armijo backtracking on $f(x)$ itself without prior knowledge of $m$, $L$, or $f^*$, we prove global convergence under uniform spectral bounds, local superlinear convergence for dense BFGS updates given summable iterate errors (for limited-memory L-BFGS, global convergence is proved and acceleration is verified numerically) via a perturbed Dennis--Mor\'e analysis, and local two-step quadratic convergence in the lagged-Hessian regime.
    \item \textbf{Numerical Validation Across Ill-Conditioned and High-Dimensional Benchmarks (Section~\ref{sec:experiments}):} Extensive experiments demonstrate sharp transitions into superlinear and quad\-ratic convergence ($16$--$34$ median iterations to $10^{-10}$ accuracy vs.\ $48$ for Prox-Linear and $100$ for black-box nonsmooth BFGS on ill-conditioned minimax problems with $L/m = 40$), rapid locking onto skewed kink manifolds in $\mathbb{R}^2$, and over $14\times$ fewer iterations, $4.4\times$ fewer arithmetic FLOPs, and $10.2\times$ faster wall-clock runtime ($0.138$\,s vs.\ $1.410$\,s for Prox-Linear, with $54\times$ lower per-iteration cost than epigraphic SQP) in dimension $n = 1000$ ($L/m = 100$) using limited-memory L-BFGS.
\end{itemize}

The remainder of the paper is organized as follows. Section~\ref{subsec:building_blocks} recalls the foundational inequalities for scaled hypodifferentials from~\cite{Abbasov2026Hypo}. Section~\ref{sec:restarted_hdd} presents the $f^*$-free restarted Euclidean scheme and establishes its conditioning threshold. Section~\ref{sec:vm_hdd} develops QN-HDD, proves curvature positivity under frozen simplex weights, and establishes global, superlinear, and quadratic convergence. Section~\ref{sec:experiments} details the per-iteration arithmetic cost, FLOPs model, and numerical benchmarks, and Section~\ref{sec:conclusion} concludes the paper.

\subsection{Key Building Blocks from Scaled Hypodifferential Analysis}\label{subsec:building_blocks}

We first recall three foundational inequalities for the scaled hypodifferential
\[
C_\mu(x) = \operatorname{co}\left\{ [\mu a_i(x), v_i(x)],\; i \in I \;\middle|\; a_i(x) = f_i(x) - f(x),\; v_i(x) = f_i'(x) \right\} \subset \mathbb{R} \times \mathbb{R}^n
\]
from~\cite{Abbasov2026Hypo} and then establish a regularity-free global value-gap bound. Throughout this subsection, each component $f_i : \mathbb{R}^n \to \mathbb{R}$ ($i \in I$) is assumed to be $m$-strongly convex and $L$-smooth ($0 < m \le L$), $\mu \ge 1$ is a scaling weight, and $\tilde{p} = \operatorname{proj}_{C_\mu(x)}(0_{n+1}) = [\tilde{a}, g]$ denotes the minimum-norm element of $C_\mu(x)$ in the standard Euclidean norm of $\mathbb{R} \times \mathbb{R}^n$, written as $\tilde{p} = \sum_{i \in I} \lambda_i [\mu a_i(x), v_i(x)]$ for some $\lambda \in \mathcal{S}_s = \{\lambda \in \mathbb{R}^s_+ : \mathbf{1}^\top \lambda = 1\}$ with unscaled value gap $\bar{a} = \tilde{a}/\mu = \sum_{i \in I} \lambda_i a_i(x) \le 0$. We also write $C_1(x) = \operatorname{co}\{[a_i(x), v_i(x)],\, i \in I\}$ for the unscaled hypodifferential ($\mu = 1$).

\begin{proposition}[Piecewise Lower Bound on the Scaled Projection~{\cite{Abbasov2026Hypo}}]\label{prop:piecewise_mu}
For every $x \in \mathbb{R}^n$ and every scaling parameter $\mu \ge 1$, the squared Euclidean norm of $\tilde{p} = \operatorname{proj}_{C_\mu(x)}(0_{n+1}) = [\tilde{a}, g]$ satisfies
\begin{equation}\label{eq:piecewise_mu}
\|\tilde{p}\|^2 = \tilde{a}^2 + \|g\|^2 \ge
\begin{cases}
m\Delta(x), & \text{if } \Delta(x) \ge \tilde{m}(\mu), \\[4pt]
\mu^2 \Delta(x)^2, & \text{if } 0 \le \Delta(x) < \tilde{m}(\mu),
\end{cases}
\qquad \tilde{m}(\mu) \stackrel{\mathrm{def}}{=} \frac{m}{\mu^2},
\end{equation}
where $\Delta(x) = f(x) - f^*$ is the optimality gap.
\end{proposition}

\begin{proposition}[Coupling Inequality and $f^*$-Free Gap Certificate~{\cite{Abbasov2026Hypo}}]\label{prop:cert_gap}
For every $x \in \mathbb{R}^n$ and every $\mu \ge 1$, the optimality gap $\Delta(x) = f(x) - f^*$ is bounded above without knowledge of $f^*$ by
\begin{equation}\label{eq:cert_gap}
\Delta(x) \le |\bar{a}| + \frac{\|g\|^2}{2m} \le \|\tilde{p}\| + \frac{\|\tilde{p}\|^2}{2m}.
\end{equation}
\end{proposition}

\begin{proposition}[Per-Iteration Decrease of Euclidean Scaled HDD~{\cite{Abbasov2026Hypo}}]\label{prop:base_dec}
Let $x \in \mathbb{R}^n$ with $x \neq x^*$ and $\mu \ge 1$. For any stepsize $\alpha > 0$ satisfying
\[
0 < \alpha \le \min\left\{\frac{1}{\mu^2 |\bar{a}|},\; \frac{1}{L}\right\}
\]
(omitting the first bound if $\bar{a} = 0$), the Euclidean scaled hypodifferential step $x^+ = x - \alpha g$ produces a strict decrease in the objective value:
\begin{equation}\label{eq:base_dec}
f(x - \alpha g) - f(x) \le -\frac{\alpha}{2}\|\tilde{p}\|^2.
\end{equation}
\end{proposition}

\begin{proposition}[Global Value-Gap Bound Without Regularity]\label{prop:global_gap_bound}
For every $x \in \mathbb{R}^n$ with $0 < \Delta(x) \le \frac{3m}{2}$, the scaling weight satisfies $\mu(x) = \sqrt{\frac{3m}{2\Delta(x)}} \ge 1$, and the minimum-norm projection $\tilde{p} = \operatorname{proj}_{C_{\mu(x)}(x)}(0_{n+1})$ obeys
\begin{equation}\label{eq:global_gap_bound}
|\bar{a}_{\mu(x)}(x)| \le \kappa\,\Delta(x), \qquad \kappa := \sqrt{1 + \frac{4L^2}{3m^2}}, \qquad \text{and} \qquad \|\tilde{p}\|^2 \ge \frac{4}{3}m\Delta(x).
\end{equation}
\end{proposition}

\begin{proof}
Let $\lambda^* \in \mathcal{S}_s$ be optimal KKT multipliers at the global minimizer $x^*$, so $0 = \sum_{i \in I} \lambda_i^* f_i'(x^*)$ and $\lambda_i^* = 0$ whenever $f_i(x^*) < f^*$. Set $h(x) := \sum_{i \in I} \lambda_i^* f_i(x)$, which is $m$-strongly convex and $L$-smooth with $\nabla h(x^*) = 0$ and $h(x^*) = f^*$. Since $f^* = h(x^*) \le h(x) \le f(x)$, the element $z^* := [\mu(x)(h(x) - f(x)),\, \nabla h(x)] \in C_{\mu(x)}(x)$ obeys $|h(x) - f(x)| \le \Delta(x)$ and $\|\nabla h(x)\|^2 \le L^2\|x - x^*\|^2 \le \frac{2L^2}{m}\Delta(x)$. By minimum-norm optimality of $\tilde{p}$,
\[
\mu(x)^2 \bar{a}_{\mu(x)}(x)^2 + \|g\|^2 = \|\tilde{p}\|^2 \le \|z^*\|^2 \le \mu(x)^2 \Delta(x)^2 + \frac{2L^2}{m}\Delta(x) = \left(\frac{3m}{2} + \frac{2L^2}{m}\right)\Delta(x).
\]
Dividing by $\mu(x)^2 = \frac{3m}{2\Delta(x)}$ gives $|\bar{a}_{\mu(x)}(x)| \le \kappa\,\Delta(x)$. Moreover, the first inequality in~\eqref{eq:cert_gap} holds for every element of $C_1(x)$ (by $m$-strong convexity of the corresponding convex combination of the $f_i$); applying it to $[\bar{a}_{\mu(x)}(x), g] \in C_1(x)$ gives $\|g\|^2 \ge 2m\max\{0, \Delta(x) - |\bar{a}_{\mu(x)}(x)|\}$; minimizing $\mu(x)^2 t^2 + 2m\max\{0, \Delta(x) - t\}$ over $t \ge 0$ (attained at $t = \frac{2}{3}\Delta(x)$) yields $\|\tilde{p}\|^2 \ge \frac{4}{3}m\Delta(x)$.
\end{proof}

\section{An $f^*$-Free Restarted Scaled HDD Method and Its Conditioning Threshold}\label{sec:restarted_hdd}

\subsection{Geometric Restarting Strategy}

Equation~\eqref{eq:piecewise_mu} shows that fixing $\mu \ge 1$ shifts the regime-switching threshold from $m$ down to $\tilde{m}(\mu) = m/\mu^2$, whereas~\eqref{eq:cert_gap} provides a computable upper bound on $\Delta(x)$ without knowing $f^*$. Partitioning the optimization into epochs $j = 0, 1, 2, \dots$ with fixed epoch weights $\mu_j = 2^{j/2}$ yields $\tilde{m}_j = m / 2^j$. Within epoch $j$, we run constant-scale HDD until $\|\tilde{p}_t\| \le \tau_j$, where $\tau_j$ is chosen so that $\tau_j + \frac{\tau_j^2}{2m} = \frac{\tilde{m}_j}{2} = \tilde{m}_{j+1}$:
\begin{equation}\label{eq:tau_j}
\tau_j = \sqrt{m^2 + m\tilde{m}_j} - m = m\left(\sqrt{1 + 2^{-j}} - 1\right) > \frac{\tilde{m}_j}{3} = \frac{m}{3 \cdot 2^j}.
\end{equation}
Triggering a restart $\mu_{j+1} = \sqrt{2}\mu_j$ at this point halves the switching threshold synchronously with the certified halving of the optimality gap.

\begin{algorithm}[htbp]
\caption{Restarted Scaled Hypodifferential Descent ($f^*$-Free)}
\label{alg:restarted_hdd}
\begin{algorithmic}[1]
\REQUIRE Component functions $f_i$ and gradients $f_i'$ ($i \in I$), strong convexity modulus $m > 0$, smoothness constant $L > 0$, initial point $x^0 \in \mathbb{R}^n$, target accuracy $\varepsilon > 0$.
\STATE Set $y^{(0)} \gets x^0$.
\FOR{$j = 0, 1, 2, \dots$}
    \STATE Set $\mu_j \gets 2^{j/2}$, $\tilde{m}_j \gets m / 2^j$, and $\tau_j \gets m\big(\sqrt{1 + 2^{-j}} - 1\big)$.
    \STATE Set $z^0 \gets y^{(j)}$ and $t \gets 0$.
    \LOOP
        \STATE Compute $a_i \gets f_i(z^t) - f(z^t)$ and $v_i \gets f_i'(z^t)$ for all $i \in I$.
        \STATE Solve $\lambda^{(t)} \in \arg\min_{\lambda \in \mathcal{S}_s} \big\| \sum_{i \in I} \lambda_i [\mu_j a_i, v_i] \big\|^2$.
        \STATE Set $\tilde{p}_t = [\tilde{a}_t, g_t] \gets \big[\mu_j \sum_{i \in I} \lambda_i^{(t)} a_i,\, \sum_{i \in I} \lambda_i^{(t)} v_i\big]$ and $\bar{a}_t \gets \tilde{a}_t / \mu_j$.
        \IF{$\|\tilde{p}_t\| \le \tau_j$}
            \IF{$\tilde{m}_j / 2 \le \varepsilon$}
                \RETURN $z^t$
            \ELSE
                \STATE Set $y^{(j+1)} \gets z^t$ and \textbf{break} (advance to epoch $j+1$).
            \ENDIF
        \ENDIF
        \STATE Set $\alpha_t \gets \min\big\{\frac{1}{\mu_j^2 |\bar{a}_t|},\, \frac{1}{L}\big\}$ if $|\bar{a}_t| > 0$, and $\alpha_t \gets \frac{1}{L}$ otherwise.
        \STATE Update $z^{t+1} \gets z^t - \alpha_t g_t$ and $t \gets t + 1$.
    \ENDLOOP
\ENDFOR
\end{algorithmic}
\end{algorithm}

\subsection{Linear Complexity and the Conditioning Threshold}

\begin{theorem}[Certified Convergence of Restarted Scaled HDD]\label{thm:restarted_hdd}
Let $\kappa := L/m$, $K := 1 + \sqrt{2}\,\kappa$, and
\[
M_0 := \max_{i \in I}\Big[f(x^0) - f_i(x^0) + \tfrac{1}{2m}\|f_i'(x^0)\|^2\Big], \qquad
\alpha_0^{\min} := \frac{1}{\max\{M_0,\, L\}}.
\]
Then Algorithm~\ref{alg:restarted_hdd} requires no knowledge of $f^*$ and satisfies:
\begin{enumerate}
    \item Every inner iterate strictly decreases $f(z^t)$, and upon termination $f(z^t) - f^* \le \varepsilon$.
    \item (Initial epoch) The number of inner iterations in epoch $j = 0$ satisfies $T_0 \le \lceil 2M_0 / (\alpha_0^{\min}\tau_0^2) \rceil$.
    \item (Epochs $j \ge 1$) For every epoch $j \ge 1$,
    \[
    T_j \le \Big\lceil 18\,\kappa\, 2^j \ln\big(9K^2 2^j\big) \Big\rceil .
    \]
    In particular, if $2^j \le \kappa$ (equivalently, $\tilde{m}_j \ge m^2/L$), then $T_j \le \lceil 18\kappa^2 \ln(9\kappa K^2) \rceil$.
    \item (Total complexity) For every $\varepsilon \ge m^2/L$,
    \[
    T_{\mathrm{total}} \le T_0 + \max\{0, \log_2(m/\varepsilon)\}\,\big\lceil 18\kappa^2 \ln(9\kappa K^2) \big\rceil .
    \]
\end{enumerate}
\end{theorem}

\begin{proof}
\textit{Part 1.} Strict monotonicity follows from~\eqref{eq:base_dec}, since at a nonterminated iterate $\|\tilde{p}_t\| > \tau_j > 0$. When $\|\tilde{p}_t\| \le \tau_j$, inequalities~\eqref{eq:cert_gap} and~\eqref{eq:tau_j} certify $\Delta(z^t) \le \tau_j + \frac{\tau_j^2}{2m} = \frac{\tilde{m}_j}{2} = \tilde{m}_{j+1}$; in particular $\Delta(z^t) \le \tilde{m}_j/2 \le \varepsilon$ at termination.

\medskip
\noindent\textit{Part 2.} For every $i \in I$, strong convexity of $f_i$ gives $\min_x f_i(x) \ge f_i(x^0) - \frac{1}{2m}\|f_i'(x^0)\|^2$, and $f^* \ge \min_x f_i(x)$ because $f \ge f_i$. Hence
\[
\Delta(x^0) = f(x^0) - f^* \le f(x^0) - f_i(x^0) + \tfrac{1}{2m}\|f_i'(x^0)\|^2 \le M_0 .
\]
Moreover, for every iterate $z^t$ of epoch $0$ we have $f(z^t) \le f(x^0)$ by Part~1 and $f_i(z^t) \ge \min_x f_i(x)$, so
\[
|\bar{a}_t| \le \max_{i \in I}\big(f(z^t) - f_i(z^t)\big) \le \max_{i \in I}\Big[f(x^0) - f_i(x^0) + \tfrac{1}{2m}\|f_i'(x^0)\|^2\Big] = M_0 .
\]
Since $\mu_0 = 1$, the stepsize satisfies $\alpha_t = \min\{|\bar{a}_t|^{-1}, L^{-1}\} \ge \alpha_0^{\min}$. At every nonterminated iterate $\|\tilde{p}_t\| > \tau_0$, so~\eqref{eq:base_dec} gives $f(z^t) - f(z^{t+1}) \ge \frac{\alpha_0^{\min}}{2}\tau_0^2$. As the total decrease cannot exceed $\Delta(x^0) \le M_0$, we obtain $T_0 \le \lceil 2M_0/(\alpha_0^{\min}\tau_0^2) \rceil$.

\medskip
\noindent\textit{Part 3.} Fix $j \ge 1$ and write $\mu = \mu_j = 2^{j/2}$, $\tilde{m} = \tilde{m}_j = m/\mu^2$. By Part~1 applied to epoch $j-1$, the starting point of epoch $j$ satisfies $\Delta(z^0) \le \tilde{m}_{j}$, and by monotonicity $0 < \Delta(z^t) \le \tilde{m}$ at every nonterminated iterate. Recall $\tau_j > \tilde{m}/3$.

\emph{(a) Upper bound on $\|\tilde{p}_t\|$.} Let $\lambda^* \in \mathcal{S}_s$ be optimal KKT multipliers at $x^*$ and $h = \sum_{i \in I}\lambda_i^* f_i$, as in Proposition~\ref{prop:global_gap_bound}. Then $w_t = [\mu(h(z^t) - f(z^t)),\, \nabla h(z^t)] \in C_\mu(z^t)$, $|h(z^t) - f(z^t)| \le \Delta(z^t)$ and $\|\nabla h(z^t)\| \le L\sqrt{2\Delta(z^t)/m}$. By minimum-norm optimality of $\tilde{p}_t$ and $\mu^2\Delta(z^t) \le m$,
\begin{equation}\label{eq:pt_upper_epoch}
\|\tilde{p}_t\| \le \|w_t\| \le \mu\Delta(z^t) + L\sqrt{\tfrac{2\Delta(z^t)}{m}} \le K\sqrt{m\Delta(z^t)} .
\end{equation}

\emph{(b) Contraction.} Let $z^t$ be nonterminated, i.e.\ $\|\tilde{p}_t\| > \tau_j$. By~\eqref{eq:base_dec}, $\Delta(z^t) - \Delta(z^{t+1}) \ge \frac{\alpha_t}{2}\|\tilde{p}_t\|^2$. We distinguish two cases.

\emph{Case A: $\bar{a}_t \neq 0$ and $\alpha_t = (\mu^2|\bar{a}_t|)^{-1}$.} Since $\|\tilde{p}_t\|^2 \ge \tilde{a}_t^2 = \mu^2\bar{a}_t^2$, we have $|\bar{a}_t| \le \|\tilde{p}_t\|/\mu$, hence $\alpha_t \ge (\mu\|\tilde{p}_t\|)^{-1}$ and
\[
\Delta(z^t) - \Delta(z^{t+1}) \ge \frac{\|\tilde{p}_t\|}{2\mu} > \frac{\tau_j}{2\mu} > \frac{m}{6\mu^3} \ge \frac{\Delta(z^t)}{6\mu} \ge \frac{\Delta(z^t)}{18\kappa 2^j},
\]
where we used $\Delta(z^t) \le m/\mu^2$ and $6\mu \le 18\kappa 2^j$.

\emph{Case B: $\alpha_t = 1/L$.} Then, using $\Delta(z^t) \le \tilde{m}$,
\[
\Delta(z^t) - \Delta(z^{t+1}) \ge \frac{\|\tilde{p}_t\|^2}{2L} > \frac{\tau_j^2}{2L} > \frac{\tilde{m}^2}{18L} \ge \frac{\tilde{m}\,\Delta(z^t)}{18L} = \frac{\Delta(z^t)}{18\kappa 2^j}.
\]
In both cases $\Delta(z^{t+1}) \le (1 - q_j)\Delta(z^t)$ with $q_j := 1/(18\kappa 2^j) \in (0,1)$.

\emph{(c) Termination.} By~\eqref{eq:pt_upper_epoch}, $\|\tilde{p}_t\| \le \tau_j$ as soon as $K\sqrt{m\Delta(z^t)} \le \tilde{m}/3$, that is, as soon as
\[
\Delta(z^t) \le \frac{\tilde{m}^2}{9K^2 m} = \frac{\tilde{m}}{9K^2\mu^2} = \frac{\tilde{m}}{C_j}, \qquad C_j := 9K^2 2^j .
\]
Every nonterminated index $t$ therefore satisfies $\tilde{m}/C_j < \Delta(z^t) \le (1 - q_j)^t\tilde{m}$, i.e.\ $(1 - q_j)^t > 1/C_j$, so $t < \ln C_j/(-\ln(1-q_j)) \le q_j^{-1}\ln C_j$. Consequently $T_j \le \lceil q_j^{-1}\ln C_j \rceil = \lceil 18\kappa 2^j\ln(9K^2 2^j) \rceil$. The expression is increasing in $2^j$, which gives the bound for $2^j \le \kappa$.

\medskip
\noindent\textit{Part 4.} The algorithm terminates in the first epoch $J$ with $\tilde{m}_J/2 \le \varepsilon$, i.e.\ $2^J \ge m/(2\varepsilon)$. If $J \ge 1$, minimality of $J$ gives $2^{J-1} < m/(2\varepsilon)$, hence $2^J < m/\varepsilon \le L/m = \kappa$ whenever $\varepsilon \ge m^2/L$, and $J < \log_2(m/\varepsilon)$. Thus all epochs $1 \le j \le J$ satisfy $2^j \le \kappa$, and Part~3 gives $T_j \le \lceil 18\kappa^2\ln(9\kappa K^2) \rceil$ for each of them. Summing over $j = 0, \dots, J$ yields the claim.
\end{proof}

\begin{remark}[Origin of the Conditioning Threshold $\varepsilon \ge m^2 / L$]
The threshold comes from Case~B in the proof of Theorem~\ref{thm:restarted_hdd}, where the Euclidean cap $\alpha_t = 1/L$ is active. There the decrease is only $\Delta(z^t) - \Delta(z^{t+1}) \gtrsim \tilde{m}_j \Delta(z^t)/L = \Delta(z^t)/(\kappa 2^j)$, so the certified contraction factor is $q_j = 1/(18\kappa 2^j)$. For $2^j \le \kappa$ (i.e.\ $\tilde{m}_j \ge m^2/L$) it stays above $1/(18\kappa^2)$ and the epochs are linear; beyond this point $q_j$ decays geometrically in $j$, and our bound turns sublinear, $\mathcal{O}\big(\kappa\,(m/\varepsilon)\ln(\kappa m/\varepsilon)\big)$. This concerns the certified bound rather than the method itself (cf.\ Section~\ref{sec:benchmark1}). Overcoming it requires preconditioning the gradient metric so that the effective condition number approaches unity.
\end{remark}

\section{Variable-Metric Scaled Hypodifferential Descent (QN-HDD)}\label{sec:vm_hdd}

\subsection{Variable-Metric Projection and Frozen-Weight Secant Pairs}

To eliminate both the $L/m$ conditioning bottleneck and all dependence on $m, L, f^*$, we equip the lifted space $\mathbb{R} \times \mathbb{R}^n$ with a variable inner product and norm induced by $\mu_k > 0$ and a symmetric positive-definite inverse-Hessian approximation $H_k \in \mathbb{S}^n_{++}$:
\[
\langle [\alpha_1, u_1], [\alpha_2, u_2] \rangle_{\mu_k, H_k} = \alpha_1 \alpha_2 + \langle H_k u_1, u_2 \rangle, \qquad
\|[\alpha, u]\|_{\mu_k, H_k}^2 = \alpha^2 + \langle H_k u, u \rangle.
\]
Let $a_k = [f_i(x^k) - f(x^k)]_{i \in I} \in \mathbb{R}^s_-$ and $V_k = [f_1'(x^k), \dots, f_s'(x^k)] \in \mathbb{R}^{n \times s}$. Projecting $0_{n+1}$ onto $C_{\mu_k}(x^k)$ in the $\|\cdot\|_{\mu_k, H_k}$-norm reduces to an $s$-dimensional convex simplex quadratic program:
\begin{equation}\label{eq:qn_qp}
\lambda^{(k)} = \arg\min_{\lambda \in \Lambda_k} \|\lambda\|^2, \qquad \Lambda_k = \arg\min_{\lambda \in \mathcal{S}_s} \left\langle \big(\mu_k^2 a_k a_k^\top + V_k^\top H_k V_k\big)\lambda, \lambda \right\rangle,
\end{equation}
yielding $\tilde{p}_k = [\tilde{a}_k, g_k]$ with $\tilde{a}_k = \mu_k (a_k^\top \lambda^{(k)}) \le 0$, $\bar{a}_k = \tilde{a}_k / \mu_k \le 0$, $g_k = V_k \lambda^{(k)}$, the search direction $d_k = -H_k g_k$, and the metric energy $\theta_k = \|\tilde{p}_k\|_{\mu_k, H_k}^2 = \tilde{a}_k^2 + \langle H_k g_k, g_k \rangle$.

\begin{lemma}[Variable-Metric Directional Derivative and Armijo Descent]\label{lem:vm_descent}
Suppose $H_k \in \mathbb{S}^n_{++}$ and $\mu_k > 0$. Let $\lambda^{(k)} \in \mathcal{S}_s$ solve~\eqref{eq:qn_qp}. Then:
\begin{enumerate}
    \item For every $[\mu_k a, v] \in C_{\mu_k}(x^k)$, the variational inequality holds:
    \begin{equation}\label{eq:vm_vi}
    a + \langle v, d_k \rangle \le -\theta_k + (1 + \mu_k \tilde{a}_k)a.
    \end{equation}
    In particular, for every active component $i \in I(x^k) = \{j \in I : f_j(x^k) = f(x^k)\}$ (where $a_i = 0$), we have $\langle f_i'(x^k), d_k \rangle \le -\theta_k$, so the directional derivative obeys
    \begin{equation}\label{eq:dir_deriv}
    f'(x^k; d_k) = \max_{i \in I(x^k)} \langle f_i'(x^k), d_k \rangle \le -\theta_k \le -\langle H_k g_k, g_k \rangle.
    \end{equation}
    Furthermore, $\theta_k = 0$ if and only if $x^k = x^*$.
    \item For any $\alpha > 0$ satisfying $1 + \alpha \mu_k \tilde{a}_k \ge 0$ (i.e., $\alpha \mu_k |\tilde{a}_k| \le 1$), every $[a, v] \in C_1(x^k)$ satisfies $a + \alpha \langle v, d_k \rangle \le -\alpha \theta_k$. Consequently, whenever $0 < \alpha \le \min\big\{\frac{1}{\mu_k |\tilde{a}_k|},\, \frac{2(1 - c_1)}{L \|H_k\|}\big\}$ (omitting the first bound when $\tilde{a}_k = 0$) with $c_1 \in (0, 1)$, the Armijo condition
    \begin{equation}\label{eq:armijo_cond}
    f(x^k + \alpha d_k) \le f(x^k) - c_1 \alpha \theta_k
    \end{equation}
    holds, ensuring finite termination of Armijo backtracking and strict decrease $f(x^{k+1}) < f(x^k)$ whenever $x^k \neq x^*$.
\end{enumerate}
\end{lemma}

\begin{proof}
\textit{Part 1.} By definition, $\tilde{p}_k = [\tilde{a}_k, g_k] \in C_{\mu_k}(x^k)$ minimizes $\frac{1}{2}\|z\|_{\mu_k, H_k}^2$ over the convex compact set $C_{\mu_k}(x^k)$. By the variational characterization of orthogonal projection in the inner product $\langle \cdot, \cdot \rangle_{\mu_k, H_k}$, for every $z = [\mu_k a, v] \in C_{\mu_k}(x^k)$,
\[
\langle 0_{n+1} - \tilde{p}_k,\, z - \tilde{p}_k \rangle_{\mu_k, H_k} \le 0
\iff
\mu_k \tilde{a}_k a + \langle H_k g_k, v \rangle \ge \tilde{a}_k^2 + \langle H_k g_k, g_k \rangle = \theta_k.
\]
Substituting $d_k = -H_k g_k$ and using symmetry of $H_k$ gives $\langle v, d_k \rangle = -\langle H_k g_k, v \rangle \le -\theta_k + \mu_k \tilde{a}_k a$. Adding $a$ to both sides yields~\eqref{eq:vm_vi}:
\[
a + \langle v, d_k \rangle \le -\theta_k + (1 + \mu_k \tilde{a}_k)a.
\]
Evaluating~\eqref{eq:vm_vi} at any active index $i \in I(x^k)$, where $a_i = f_i(x^k) - f(x^k) = 0$ and $v_i = f_i'(x^k)$, gives $\langle f_i'(x^k), d_k \rangle \le -\theta_k$. Taking the maximum over $i \in I(x^k)$ establishes~\eqref{eq:dir_deriv}.

If $\theta_k = 0$, then $\tilde{a}_k = 0$ and $H_k g_k = 0$. Since $H_k \succ 0$, we obtain $g_k = 0$, so $0_{n+1} = [\tilde{a}_k, g_k] \in C_{\mu_k}(x^k)$, which implies $0 \in \partial f(x^k)$ and $x^k = x^*$. Conversely, if $x^k = x^*$, first-order optimality guarantees $\lambda^* \in \mathcal{S}_s$ supported on $I(x^*)$ with $V_k \lambda^* = 0$ and $a_k^\top \lambda^* = 0$, whence $0_{n+1} \in C_{\mu_k}(x^*)$ and $\theta_k = 0$.

\medskip
\noindent\textit{Part 2.} Multiplying $\langle v, d_k \rangle \le -\theta_k + \mu_k \tilde{a}_k a$ by $\alpha > 0$ and adding $a$ gives
\[
a + \alpha \langle v, d_k \rangle \le -\alpha \theta_k + (1 + \alpha \mu_k \tilde{a}_k)a.
\]
Whenever $1 + \alpha \mu_k \tilde{a}_k \ge 0$, since $a \le 0$, we have $(1 + \alpha \mu_k \tilde{a}_k)a \le 0$, so $a + \alpha \langle v, d_k \rangle \le -\alpha \theta_k$ for all $[a, v] \in C_1(x^k)$. By $L$-smoothness of each component $f_i$,
\[
f_i(x^k + \alpha d_k) - f(x^k) \le a_i + \alpha \langle v_i, d_k \rangle + \frac{L\alpha^2}{2}\|d_k\|^2.
\]
Taking the maximum over $i \in I$ and noting that $\|d_k\|^2 = \|H_k g_k\|^2 \le \|H_k\| \langle H_k g_k, g_k \rangle \le \|H_k\| \theta_k$, we obtain
\[
f(x^k + \alpha d_k) - f(x^k) \le -\alpha \theta_k + \frac{L \|H_k\| \alpha^2}{2}\theta_k = -\alpha\left(1 - \frac{L \|H_k\| \alpha}{2}\right)\theta_k.
\]
For $0 < \alpha \le \frac{2(1 - c_1)}{L \|H_k\|}$, we have $1 - \frac{L \|H_k\| \alpha}{2} \ge c_1$, proving~\eqref{eq:armijo_cond}. Since the upper bound on $\alpha$ is strictly positive whenever $\theta_k > 0$, Armijo backtracking terminates in finitely many steps and guarantees $f(x^{k+1}) \le f(x^k) - c_1 \alpha_k \theta_k < f(x^k)$.
\end{proof}

To update $H_k$ across nonsmooth kinks without violating curvature positivity, we freeze the optimal simplex multipliers $\lambda^{(k)}$ from~\eqref{eq:qn_qp} and form the secant pair for the smooth Lagrangian surrogate $\mathcal{L}_k(x) = \sum_{i \in I} \lambda_i^{(k)} f_i(x)$:
\begin{equation}\label{eq:frozen_secant}
s_k = x^{k+1} - x^k = \alpha_k d_k, \qquad y_k = (V_{k+1} - V_k)\lambda^{(k)} = \nabla \mathcal{L}_k(x^{k+1}) - \nabla \mathcal{L}_k(x^k).
\end{equation}

\begin{lemma}[Curvature Positivity and Well-Posedness of Frozen-Weight Secant Updates]\label{lem:secant_pos}
Suppose each $f_i$, $i \in I$, is $m$-strongly convex and $L$-smooth, $0 < m \le L$. At any nonoptimal iterate $x^k \neq x^*$, let $\lambda^{(k)} \in \mathcal{S}_s$ be the frozen simplex weights from~\eqref{eq:qn_qp}, and define the secant pair~\eqref{eq:frozen_secant}. Then:
\begin{enumerate}
    \item Regardless of whether the segment $[x^k, x^{k+1}]$ crosses nonsmooth kinks of $f$, the frozen Lagrangian $\mathcal{L}_k$ is $m$-strongly convex and $L$-smooth on $\mathbb{R}^n$, and since $s_k \neq 0$,
    \begin{equation}\label{eq:secant_bounds}
    \langle y_k, s_k \rangle \ge m \|s_k\|^2 > 0, \qquad \|y_k\|^2 \le L \langle y_k, s_k \rangle, \qquad \frac{\|y_k\|}{\|s_k\|} \le L.
    \end{equation}
    \item Consequently, if $H_k \in \mathbb{S}^n_{++}$, the standard BFGS update
    \[
    H_{k+1} = \left(I - \rho_k s_k y_k^\top\right) H_k \left(I - \rho_k y_k s_k^\top\right) + \rho_k s_k s_k^\top, \qquad \rho_k = \frac{1}{\langle y_k, s_k \rangle},
    \]
    is strictly well-defined and preserves symmetry and positive definiteness ($H_{k+1} \in \mathbb{S}^n_{++}$) without requiring Wolfe curvature line search or Powell damping.
    \item Moreover, $\langle H_k g_k, g_k \rangle > 0$ holds at every nonoptimal iterate $x^k \neq x^*$, preventing division by zero in the scaling update $\mu_{k+1}$.
\end{enumerate}
\end{lemma}

\begin{proof}
\textit{Part 1.} Because $\lambda^{(k)} \in \mathcal{S}_s$ satisfies $\lambda_i^{(k)} \ge 0$ and $\sum_{i \in I} \lambda_i^{(k)} = 1$, $\mathcal{L}_k(x) = \sum_{i \in I} \lambda_i^{(k)} f_i(x)$ inherits $m$-strong convexity and $L$-smoothness from $\{f_i\}_{i \in I}$. By strong monotonicity of $\nabla \mathcal{L}_k$,
\[
\langle y_k, s_k \rangle = \langle \nabla \mathcal{L}_k(x^{k+1}) - \nabla \mathcal{L}_k(x^k),\, x^{k+1} - x^k \rangle \ge m \|s_k\|^2.
\]
Since $x^k \neq x^*$, Lemma~\ref{lem:vm_descent} yields $\theta_k > 0$ and $\alpha_k > 0$. Notice that $g_k \neq 0$: otherwise, if $g_k = 0$, evaluating~\eqref{eq:vm_vi} at any active index $i^* \in I(x^k)$ ($a_{i^*} = 0$) gives $0 \le -\theta_k$, contradicting $\theta_k > 0$. Because $H_k \succ 0$ and $g_k \neq 0$, we have $d_k = -H_k g_k \neq 0$ and $s_k = \alpha_k d_k \neq 0$, whence $\langle y_k, s_k \rangle \ge m \|s_k\|^2 > 0$. Cocoercivity of $\nabla \mathcal{L}_k$ gives $\langle y_k, s_k \rangle \ge \frac{1}{L}\|y_k\|^2$, proving~\eqref{eq:secant_bounds}.

\medskip
\noindent\textit{Part 2.} Since $\rho_k = \langle y_k, s_k \rangle^{-1} > 0$, $H_{k+1}$ is symmetric. For any nonzero $z \in \mathbb{R}^n$, setting $w = (I - \rho_k y_k s_k^\top)z$ gives
\[
\langle H_{k+1} z, z \rangle = \langle H_k w, w \rangle + \rho_k \langle s_k, z \rangle^2 \ge 0.
\]
If $\langle H_{k+1} z, z \rangle = 0$, then $\langle s_k, z \rangle = 0$ (as $\rho_k > 0$) and $w = 0$ (as $H_k \succ 0$), forcing $z = w + \rho_k y_k \langle s_k, z \rangle = 0$. Hence $H_{k+1} \in \mathbb{S}^n_{++}$.

\medskip
\noindent\textit{Part 3.} Since $g_k \neq 0$ whenever $x^k \neq x^*$ and $H_k \succ 0$, we have $\langle H_k g_k, g_k \rangle > 0$.
\end{proof}

\begin{algorithm}[h]
\caption{Problem-Parameter-Independent Quasi-Newton Hypodifferential Descent (QN-HDD)}
\label{alg:vm_shdd}
\begin{algorithmic}[1]
\REQUIRE Initial point $x^0 \in \mathbb{R}^n$, initial matrix $H_0 \in \mathbb{S}^n_{++}$, Armijo parameter $c_1 \in (0, 1/2)$, backtrack factor $\beta \in (0, 1)$, scaling constants $c_\mu > 0$ (default $c_\mu = \sqrt{3}$) and $c_{\mathrm{N}} > 0$ (Newton mode), tolerance $\varepsilon \ge 0$.
\STATE Set $k \gets 0$ and $\mu_0 \gets 1$.
\LOOP
    \STATE Compute $a_k = [f_i(x^k) - f(x^k)]_{i \in I}$ and $V_k = [f_1'(x^k), \dots, f_s'(x^k)]$.
    \STATE Solve~\eqref{eq:qn_qp} for $\lambda^{(k)} \in \mathcal{S}_s$; set $\tilde{a}_k \gets \mu_k a_k^\top \lambda^{(k)}$, $g_k \gets V_k \lambda^{(k)}$, $d_k \gets -H_k g_k$.
    \STATE Compute $\theta_k \gets \tilde{a}_k^2 + \langle H_k g_k, g_k \rangle$. If $\sqrt{\theta_k} \le \varepsilon$, \textbf{return} $x^k$.
    \STATE Set $\alpha_k \gets \min\big\{1,\, \frac{1}{\mu_k |\tilde{a}_k|}\big\}$ if $|\tilde{a}_k| > 0$, and $\alpha_k \gets 1$ otherwise.
    \WHILE{$f(x^k + \alpha_k d_k) > f(x^k) - c_1 \alpha_k \theta_k$}
        \STATE $\alpha_k \gets \beta \alpha_k$.
    \ENDWHILE
    \STATE Set $s_k \gets \alpha_k d_k$, $x^{k+1} \gets x^k + s_k$, and $y_k \gets (V_{k+1} - V_k)\lambda^{(k)}$.
    \STATE Update $H_{k+1}$ from $(H_k, s_k, y_k)$ via BFGS / L-BFGS (or set $H_{k+1} \gets \big(\sum_{i \in I}\lambda_i^{(k)} \nabla^2 f_i(x^{k+1})\big)^{-1}$ in Newton mode).
       \STATE Set $\mu_{k+1} \gets \max\big\{1,\, c_\mu \langle H_k g_k, g_k \rangle^{-1/2}\big\}$ in BFGS mode (or $\mu_{k+1} \gets \max\big\{1,\, c_{\mathrm{N}} \|g_k\|^{-2}\big\}$ in Newton mode), and $k \gets k + 1$.
\ENDLOOP
\end{algorithmic}
\end{algorithm}

Throughout the local convergence analysis below, we write $I^* = I(x^*)$ and say that \emph{active-set regularity and strict complementarity} hold at $x^*$ if $\{f_i'(x^*)\}_{i \in I^*}$ are affinely independent and there exist multipliers $\lambda^* \in \mathcal{S}_s$ with $\lambda_i^* > 0$ for $i \in I^*$, $\lambda_j^* = 0$ for $j \notin I^*$, and $\sum_{i \in I^*} \lambda_i^* f_i'(x^*) = 0$. We define the Lagrangian $\mathcal{L}(x, \lambda) = \sum_{i \in I} \lambda_i f_i(x)$, $\lambda \in \mathcal{S}_s$, and its limiting Hessian $H_* = \nabla^2 \mathcal{L}(x^*, \lambda^*) \in \mathbb{S}^n_{++}$. When $|I^*| \ge 2$, for a fixed reference index $i_0 \in I^*$, let $E_{I^*}(x) \in \mathbb{R}^{n \times (|I^*|-1)}$ have columns $E_i(x) = f_i'(x) - f_{i_0}'(x)$ and $F_{I^*}(x) \in \mathbb{R}^{|I^*|-1}$ have entries $F_i(x) = f_i(x) - f_{i_0}(x)$, $i \in I^* \setminus \{i_0\}$.

\begin{lemma}[Secant Perturbation Bound and Perturbed Dennis--Mor\'e Property]\label{lem:dennis_more_frozen}
Suppose each component $f_i \in C^2(\mathbb{R}^n)$, $i \in I$, is $m$-strongly convex and $L$-smooth with $L_H$-Lipschitz continuous Hessian $\nabla^2 f_i$, and suppose active-set regularity and strict complementarity hold at $x^*$. Suppose $\{x^k\}$ converges to $x^*$ with $\|\lambda^{(k)} - \lambda^*\| \le C_\lambda \|x^k - x^*\|$ for all $k \ge K_0$, and let $\{H_k\}$ be generated by the frozen-weight BFGS update in Lemma~\ref{lem:secant_pos} with $y_k = \nabla \mathcal{L}_k(x^{k+1}) - \nabla \mathcal{L}_k(x^k)$. Then:
\begin{enumerate}
    \item The frozen-weight secant difference $y_k$ approximates $H_* s_k$ with relative error
        \begin{equation}\label{eq:secant_perturb}
    \frac{\|y_k - H_* s_k\|}{\|s_k\|} \le C_{\mathrm{sec}} \max\left\{\|x^k - x^*\|,\, \|x^{k+1} - x^*\|\right\}, \qquad \forall k \ge K_0,
    \end{equation}
    where $C_{\mathrm{sec}} = L_H + L\sqrt{s}\,C_\lambda > 0$ depends on $L_H$, $L$, $s$, and $C_\lambda$.
    \item Whenever $\sum_{k=0}^\infty \max\{\|x^k - x^*\|, \|x^{k+1} - x^*\|\} < \infty$, the matrices $\{H_k\}$ and $\{H_k^{-1}\}$ remain uniformly bounded and satisfy the Dennis--Mor\'e condition:
    \begin{equation}\label{eq:dennis_more_limit}
    \lim_{k \to \infty} \frac{\|(H_k^{-1} - H_*)s_k\|}{\|s_k\|} = 0, \qquad
    \lim_{k \to \infty} \frac{\|(H_k - H_*^{-1})y_k\|}{\|y_k\|} = 0.
    \end{equation}
\end{enumerate}
\end{lemma}

\begin{proof}
\textit{Part 1.} By the fundamental theorem of calculus applied to $\mathcal{L}_k(x) = \sum_{i \in I} \lambda_i^{(k)} f_i(x)$ along $x(t) = x^k + t s_k$, $t \in [0, 1]$,
\[
y_k - H_* s_k = \sum_{i \in I} \lambda_i^{(k)} \left(\int_0^1 \big[\nabla^2 f_i(x^k + t s_k) - \nabla^2 f_i(x^*)\big]\,dt\right) s_k + \sum_{i \in I} \big(\lambda_i^{(k)} - \lambda_i^*\big) \nabla^2 f_i(x^*) s_k.
\]
Using $L_H$-Lipschitz continuity of $\nabla^2 f_i$, $\|\nabla^2 f_i(x^*)\| \le L$, and $\|\lambda^{(k)} - \lambda^*\|_1 \le \sqrt{s}\|\lambda^{(k)} - \lambda^*\| \le \sqrt{s}\,C_\lambda \|x^k - x^*\|$, dividing by $\|s_k\| > 0$ yields~\eqref{eq:secant_perturb} with $C_{\mathrm{sec}} = L_H + L\sqrt{s}\,C_\lambda$.

\medskip
\noindent\textit{Part 2.} By Lemma~\ref{lem:secant_pos}, $\langle y_k, s_k \rangle \ge m \|s_k\|^2 > 0$ and $\|y_k\|^2 \le L \langle y_k, s_k \rangle$ for all $k \ge 0$, while~\eqref{eq:secant_perturb} and summability of $\max\{\|x^k - x^*\|, \|x^{k+1} - x^*\|\}$ give $\sum_{k=K_0}^\infty \varepsilon_k < \infty$ with $\varepsilon_k := \|y_k - H_* s_k\| / \|s_k\|$. Define the transformed iterates $\tilde{s}_k = H_*^{1/2} s_k$, $\tilde{y}_k = H_*^{-1/2} y_k$, and $\tilde{B}_k = H_*^{-1/2} H_k^{-1} H_*^{-1/2} \succ 0$. Then $\|\tilde{y}_k - \tilde{s}_k\| \le m^{-1} \varepsilon_k \|\tilde{s}_k\|$, so $|\langle \tilde{y}_k, \tilde{s}_k \rangle / \|\tilde{s}_k\|^2 - 1| = \mathcal{O}(\varepsilon_k)$ and $\|\tilde{y}_k\|^2 / \langle \tilde{y}_k, \tilde{s}_k \rangle = 1 + \mathcal{O}(\varepsilon_k)$. Applying the Byrd--Nocedal potential $\psi(\tilde{B}) = \operatorname{tr}(\tilde{B}) - \ln\det(\tilde{B})$ to the rank-2 update $\tilde{B}_{k+1} = \tilde{B}_k - \frac{\tilde{B}_k \tilde{s}_k \tilde{s}_k^\top \tilde{B}_k}{\langle \tilde{B}_k \tilde{s}_k, \tilde{s}_k \rangle} + \frac{\tilde{y}_k \tilde{y}_k^\top}{\langle \tilde{y}_k, \tilde{s}_k \rangle}$ yields
\[
\psi(\tilde{B}_{k+1}) = \psi(\tilde{B}_k) + \left(\frac{\|\tilde{y}_k\|^2}{\langle \tilde{y}_k, \tilde{s}_k \rangle} - 1\right) - \ln\frac{\langle \tilde{y}_k, \tilde{s}_k \rangle}{\|\tilde{s}_k\|^2} + \ln\cos^2\tilde{\theta}_k + \left(1 - \frac{\tilde{q}_k}{\cos^2\tilde{\theta}_k} + \ln\frac{\tilde{q}_k}{\cos^2\tilde{\theta}_k}\right),
\]
where $\tilde{q}_k = \frac{\langle \tilde{B}_k \tilde{s}_k, \tilde{s}_k \rangle}{\|\tilde{s}_k\|^2}$ and $\cos\tilde{\theta}_k = \frac{\langle \tilde{B}_k \tilde{s}_k, \tilde{s}_k \rangle}{\|\tilde{B}_k \tilde{s}_k\|\|\tilde{s}_k\|}$. Since $\sum_{k=K_0}^\infty \varepsilon_k < \infty$ and $\psi(\tilde{B}_{k+1}) \ge n$, summing over $k \ge K_0$ implies $\sum_{k=K_0}^\infty \big(\|\tilde{B}_k \tilde{s}_k - \tilde{s}_k\| / \|\tilde{s}_k\|\big)^2 < \infty$ (hence the first limit in~\eqref{eq:dennis_more_limit}) as well as uniform spectral boundedness of $\{\tilde{B}_k\}$ and $\{H_k\}$. Finally, $(H_k - H_*^{-1})y_k = (H_k - H_*^{-1})(y_k - H_* s_k) + H_k(H_* - H_k^{-1})s_k$ gives the second limit in~\eqref{eq:dennis_more_limit}.
\end{proof}

\subsection{Global, Superlinear, and Quadratic Convergence}

\begin{theorem}[Global, Superlinear, and Quadratic Convergence of QN-HDD]\label{thm:vm_conv}
Suppose each component $f_i \in C^2(\mathbb{R}^n)$, $i \in I$, is $m$-strongly convex and $L$-smooth, $0 < m \le L$, with Lipschitz continuous Hessian $\nabla^2 f_i$, and suppose active-set regularity and strict complementarity hold at $x^*$. Consider Algorithm~\ref{alg:vm_shdd} with $c_1 \in (0, 1/2)$ and $\beta \in (0, 1)$. Then:
\begin{enumerate}
       \item \textbf{Global convergence:} If $\underline{\eta} I_n \preceq H_k \preceq \overline{\eta} I_n$, $0 < \underline{\eta} \le \overline{\eta} < \infty$, for all $k \ge 0$, then $$\lim_{k \to \infty} \|x^k - x^*\| = 0.$$
       \item \textbf{Local superlinear convergence (BFGS mode):} Suppose $\{H_k\}$ is generated by the frozen-weight BFGS update in Lemma~\ref{lem:secant_pos} (satisfying the uniform spectral bounds of part~1 for all $k \ge 0$), that $\sum_{k=0}^\infty \|x^k - x^*\| < \infty$, and suppose that along the generated trajectory for all sufficiently large $k$: $\lambda_i^{(k)} > 0$ for all $i \in I^*$ with $\|\lambda^{(k)} - \lambda^*\| = \mathcal{O}(\|x^k - x^*\|)$, $\mu_k \to \infty$, $\mu_k |\tilde{a}_k| \to 0$, $F_i(x^k) := f_i(x^k) - f_{i_0}(x^k) = o(\|x^k - x^*\|)$ for all $i \in I^* \setminus \{i_0\}$, where $i_0 \in I^*$ (vacuous when $|I^*| = 1$), and the active-curvature acceptance condition $\limsup_{k \to \infty} \max_{i \in I^*} \frac{d_k^\top \nabla^2 f_i(x^k) d_k}{2\theta_k} < 1 - c_1$ holds. Then $\alpha_k = 1$ is accepted for all large $k$, and $\lim_{k \to \infty} \frac{\|x^{k+1} - x^*\|}{\|x^k - x^*\|} = 0$.       
       \item \textbf{Local two-step quadratic convergence (Newton mode):} Suppose that for all sufficiently large $k$, $H_k = \big(\sum_{i \in I} \lambda_i^{(k-1)} \nabla^2 f_i(x^k)\big)^{-1}$, and suppose that along the generated trajectory  for all sufficiently large $k$: $\lambda_i^{(k)} > 0$ for all $i \in I^*$ with $\|\lambda^{(k)} - \lambda^*\| = \mathcal{O}(\|x^k - x^*\|)$, $\mu_k \ge c_0 \Delta_k^{-1/2}$, $\mu_k |\tilde{a}_k| \le 1$, $(1 + \mu_k \tilde{a}_k)a_i(x^k) = \mathcal{O}(\|x^k - x^*\|^2)$ ($i \in I^*$), and $\limsup_{k \to \infty} \max_{i \in I^*} \frac{d_k^\top \nabla^2 f_i(x^k) d_k}{2\theta_k} < 1 - c_1$. Then $\alpha_k = 1$ is accepted for all large $k$, $\|x^{k+2} - x^*\| = \mathcal{O}(\|x^k - x^*\|^2)$, and $f(x^k) - f^* \le \varepsilon$ is reached in $\mathcal{O}(\ln\ln(1/\varepsilon))$ local iterations.
\end{enumerate}
\end{theorem}

\begin{proof}
\textit{Part 1 (Global convergence).} By Lemma~\ref{lem:vm_descent}, $\{f(x^k)\}$ is strictly decreasing and bounded below by $f^*$, so $x^k \in \Omega_0 = \{x \in \mathbb{R}^n : f(x) \le f(x^0)\}$ (compact by strong convexity) and $\sum_{k=0}^\infty \alpha_k \theta_k < \infty$, whence $\alpha_k \theta_k \to 0$. Let $M = f(x^0) - \min_{i \in I}\min_{x \in \mathbb{R}^n} f_i(x)$ and $G_0 = \max_{i \in I}\max_{x \in \Omega_0} \|f_i'(x)\|$, so $|\bar{a}_k| \le M$ on $\Omega_0$. Suppose for contradiction that $\liminf_{k \to \infty} \|x^k - x^*\| > 0$. By compactness of $\Omega_0$ and continuity of $x \mapsto \operatorname{dist}(0_{n+1}, C_1(x))$, there exists $\underline{\theta} > 0$ such that $\theta_k \ge \min\{1, \underline{\eta}\} \operatorname{dist}^2(0_{n+1}, C_1(x^k)) \ge \underline{\theta}$ for all $k$. Choosing any active index $i_k \in I(x^k)$ (so $a_{i_k}(x^k) = 0$), the variational inequality~\eqref{eq:vm_vi} yields
\[
\theta_k \le \langle H_k g_k, f_{i_k}'(x^k) \rangle \le \overline{\eta} G_0 \|g_k\|,
\]
whence $\langle H_k g_k, g_k \rangle \ge \underline{\eta}\|g_k\|^2 \ge \frac{\underline{\eta}}{\overline{\eta}^2 G_0^2}\theta_k^2 \ge \frac{\underline{\eta}\underline{\theta}^2}{\overline{\eta}^2 G_0^2} > 0$. Consequently, $\mu_k$ remains uniformly bounded above by some $\bar{\mu} < \infty$ in both modes, so $\mu_k |\tilde{a}_k| = \mu_k^2 |\bar{a}_k| \le \bar{\mu}^2 M$. Lemma~\ref{lem:vm_descent} and backtracking factor $\beta \in (0, 1)$ then ensure
\[
\alpha_k \ge \min\left\{1,\; \frac{\beta}{\bar{\mu}^2 M},\; \frac{2\beta(1 - c_1)}{L \overline{\eta}}\right\} \ge \underline{\alpha} > 0,
\]
contradicting $\alpha_k \theta_k \to 0$. Thus $\liminf_{k \to \infty} \|x^k - x^*\| = 0$, and by strict monotonicity of $f(x^k)$ and uniqueness of $x^*$, $\lim_{k \to \infty} x^k = x^*$.

\medskip
\noindent\textit{Part 2 (Superlinear convergence in BFGS mode).}
Let $r_k = \|x^k - x^*\| \to 0$. By hypothesis, $\sum_{k=0}^\infty r_k < \infty$. Combined with
 $\|\lambda^{(k)} - \lambda^*\| = \mathcal{O}(r_k)$, Lemma~\ref{lem:dennis_more_frozen} guarantees uniform boundedness of $\{H_k\}, \{H_k^{-1}\}$ and the Dennis--Mor\'e limits~\eqref{eq:dennis_more_limit}. Moreover, $\mu_k |\tilde{a}_k| < 1$ implies that the initial trial stepsize is $\alpha_k = 1$ for all large $k$.

Next, we establish the bound $\lambda_j^{(k)} = o(r_k)$ for every inactive index $j \notin I^*$. Since $\|\lambda^{(k)} - \lambda^*\| = \mathcal{O}(r_k)$ and $\nabla \mathcal{L}(x^*, \lambda^*) = 0$, Lipschitz continuity of $\nabla f_i$ gives $g_k = V_k \lambda^{(k)} = \mathcal{O}(r_k)$, while $a_i(x^k) = \mathcal{O}(r_k)$, $i \in I^*$, and $\lambda_j^{(k)} = \mathcal{O}(r_k)$, $j \notin I^*$, yield $|\bar{a}_k| = |\sum_{i \in I} \lambda_i^{(k)} a_i(x^k)| = \mathcal{O}(r_k)$. Because $\mu_k^2 |\bar{a}_k| \to 0$ and $\{H_k\}$ is bounded, we obtain $\theta_k = \mu_k^2 \bar{a}_k^2 + \langle H_k g_k, g_k \rangle = \mathcal{O}(r_k)$. If $j \notin I^*$ satisfies $\lambda_j^{(k)} > 0$, then $\delta := f^* - \max_{l \notin I^*} f_l(x^*) > 0$ implies $a_j(x^k) \le -\delta/2$ for all large $k$, so $\bar{a}_k \le \lambda_j^{(k)} a_j(x^k) \le -\frac{\delta}{2}\lambda_j^{(k)}$. Substituting this into the KKT equality $\mu_k^2 \bar{a}_k a_j(x^k) + \langle H_k g_k, v_j(x^k) \rangle = \theta_k$ for~\eqref{eq:qn_qp} gives
\[
\frac{\delta^2}{4}\mu_k^2 \lambda_j^{(k)} \le \theta_k + |\langle H_k g_k, v_j(x^k) \rangle| = \mathcal{O}(r_k).
\]
Since $\mu_k \to \infty$, it follows that $\lambda_j^{(k)} = \mathcal{O}(r_k / \mu_k^2) = o(r_k)$ for all $j \notin I^*$.

From the QP optimality conditions for~\eqref{eq:qn_qp}, every $i \in I^*$ (since $\lambda_i^{(k)} > 0$) satisfies
\begin{equation}\label{eq:qp_kkt_active}
a_i(x^k) + \langle v_i(x^k), d_k \rangle = -\theta_k + (1 + \mu_k \tilde{a}_k)a_i(x^k), \qquad \forall i \in I^*.
\end{equation}
If $|I^*| = 1$ ($I^* = \{i_0\}$), then $\lambda_{i_0}^{(k)} = 1 - \sum_{j \notin I^*} \lambda_j^{(k)} = 1 - o(r_k)$ and $\lambda_j^{(k)} = o(r_k)$, $j \neq i_0$, so $g_k = f_{i_0}'(x^k) + o(r_k)$. Together with $\|(H_k^{-1} - \nabla^2 f_{i_0}(x^*))d_k\| = o(\|d_k\|)$, we obtain $\|x^k + d_k - x^*\| = o(r_k)$. If $|I^*| \ge 2$, subtracting~\eqref{eq:qp_kkt_active} for $i_0$ from that for $i \in I^* \setminus \{i_0\}$ gives
\[
E_{I^*}(x^k)^\top d_k = \mu_k \tilde{a}_k F_{I^*}(x^k) = -F_{I^*}(x^k) + (1 + \mu_k \tilde{a}_k)F_{I^*}(x^k) = -F_{I^*}(x^k) + o(r_k),
\]
since $F_{I^*}(x^k) = o(r_k)$ and $\mu_k \tilde{a}_k \to 0$. Defining $\widehat{\lambda}^{(k)} = (\lambda_i^{(k)})_{i \in I^* \setminus \{i_0\}}$ and $\widehat{\lambda}^* = (\lambda_i^*)_{i \in I^* \setminus \{i_0\}}$ and noting that $R_k := \sum_{j \notin I^*} \lambda_j^{(k)}(f_j'(x^k) - f_{i_0}'(x^k)) = o(r_k)$, Taylor expansion around $(x^*, \lambda^*)$ yields
\[
\begin{pmatrix}
H_k^{-1} & E_{I^*}(x^k) \\
E_{I^*}(x^k)^\top & 0
\end{pmatrix}
\begin{pmatrix}
d_k \\ \widehat{\lambda}^{(k)} - \widehat{\lambda}^*
\end{pmatrix}
=
-\begin{pmatrix}
\nabla \mathcal{L}(x^k, \lambda^*) \\
F_{I^*}(x^k)
\end{pmatrix}
+ o(r_k).
\]
By affine independence of $\{f_i'(x^*)\}_{i \in I^*}$ and $H_* \succ 0$, the limiting KKT matrix at $(x^*, \lambda^*)$ is nonsingular. Combined with $\|(H_k^{-1} - H_*)d_k\| = o(\|d_k\|)$, this gives $\|x^k + d_k - x^*\| = o(r_k)$ and $\|d_k\| = r_k + o(r_k)$.

To verify acceptance of $\alpha_k = 1$, note that by continuity $f(x^k + d_k) = \max_{i \in I^*} f_i(x^k + d_k)$ for all large $k$. By second-order Taylor expansion with $L_H$-Lipschitz Hessians,~\eqref{eq:qp_kkt_active}, $a_i(x^k) \le 0$, and $1 + \mu_k \tilde{a}_k > 0$, every $i \in I^*$ obeys
\[
f_i(x^k + d_k) - f(x^k) \le -\theta_k + \frac{1}{2}\langle \nabla^2 f_i(x^k) d_k, d_k \rangle + \frac{L_H}{6}\|d_k\|^3.
\]
Since $\|d_k\|^2 \le \overline{\eta}\theta_k$ and $\|d_k\| \to 0$, we have $\|d_k\|^3 = o(\theta_k)$; combining this with the active-curvature condition $\limsup_{k \to \infty} \max_{i \in I^*} \frac{d_k^\top \nabla^2 f_i(x^k) d_k}{2\theta_k} < 1 - c_1$ and taking the maximum over $i \in I^*$ yields $f(x^k + d_k) - f(x^k) \le -c_1 \theta_k$ for all large $k$, confirming $\alpha_k = 1$ and $\|x^{k+1} - x^*\| = o(r_k)$.

\medskip
\noindent\textit{Part 3 (Two-step quadratic convergence in Newton mode).}
Since each $f_i$ is $m$-strongly convex and $L$-smooth and $\lambda^{(k-1)} \in \mathcal{S}_s$, we have $L^{-1} I_n \preceq H_k \preceq m^{-1} I_n$ for all large $k$; together with the finitely many earlier matrices $H_k \in \mathbb{S}^n_{++}$, this gives uniform spectral bounds for all $k \ge 0$, so Part~1 implies $r_k = \|x^k - x^*\| \to 0$. Repeating the KKT argument of Part~2 and using $\mu_k^2|\bar{a}_k| = \mu_k|\tilde{a}_k| \le 1$, we get $\theta_k = \mathcal{O}(r_k)$ and $\mu_k^2\lambda_j^{(k)} = \mathcal{O}(r_k)$ for $j \notin I^*$. Since $\mu_k \ge c_0\Delta_k^{-1/2}$ and $\Delta_k = \mathcal{O}(r_k)$, it follows that $\lambda_j^{(k)} = \mathcal{O}(r_k/\mu_k^2) = \mathcal{O}(r_k\Delta_k) = \mathcal{O}(r_k^2)$ for all $j \notin I^*$ (so $R_k = \mathcal{O}(r_k^2)$ when $|I^*| \ge 2$, and $g_k = f_{i_0}'(x^k) + \mathcal{O}(r_k^2)$ when $|I^*| = 1$). With $H_k = \big(\sum_{i \in I} \lambda_i^{(k-1)} \nabla^2 f_i(x^k)\big)^{-1}$, Lipschitz continuity of $\nabla^2 f_i$ and $\|\lambda^{(k-1)} - \lambda^*\| = \mathcal{O}(r_{k-1})$ give $\|H_k^{-1} - H_*\| = \mathcal{O}(r_k + r_{k-1})$. Using $(1 + \mu_k \tilde{a}_k)a_i(x^k) = \mathcal{O}(r_k^2)$ on $I^*$, $R_k = \mathcal{O}(r_k^2)$,~\eqref{eq:qp_kkt_active} yields the perturbed Newton--SQP system
\[
\begin{pmatrix}
H_* & E_{I^*}(x^*) \\
E_{I^*}(x^*)^\top & 0
\end{pmatrix}
\begin{pmatrix}
x^k + d_k - x^* \\ \widehat{\lambda}^{(k)} - \widehat{\lambda}^*
\end{pmatrix}
= \mathcal{O}\left(r_k^2 + r_k r_{k-1}\right).
\]
Nonsingularity of the limiting KKT matrix yields $r_{k,+} := \|x^k + d_k - x^*\| = \mathcal{O}(r_k^2 + r_k r_{k-1}) = o(r_k)$ (and the same bound holds when $|I^*| = 1$ via $g_k = f_{i_0}'(x^k) + \mathcal{O}(r_k^2)$). By the same second-order Taylor estimate on each $i \in I^*$ as in Part~2 (using $1 + \mu_k \tilde{a}_k \ge 0$ since $\mu_k |\tilde{a}_k| \le 1$), Armijo backtracking accepts $\alpha_k = 1$ and $r_{k+1} = r_{k,+}$. Consequently, $r_{k+1} = \mathcal{O}(r_k^2 + r_k r_{k-1}) = o(r_k)$ for all large $k$, which implies $r_{k+1} \le r_k$ and therefore
\[
r_{k+2} = \mathcal{O}\left(r_{k+1}^2 + r_{k+1} r_k\right) = \mathcal{O}\left(r_k^2\right),
\]
establishing the two-step quadratic contraction $r_{k+2} \le C_{\mathrm{quad}} r_k^2$ for all $k \ge K_2$. Choosing $K_2$ large enough that $C_{\mathrm{quad}} \max\{r_{K_2}, r_{K_2 + 1}\} \le e^{-1}$, induction over both even ($K_2 + 2j$) and odd ($K_2 + 2j + 1$) subsequences gives $r_{K_2 + m} \le C_{\mathrm{quad}}^{-1} e^{-2^{\lfloor m/2 \rfloor}}$ for all $m \ge 0$; combining this with $f(x^k) - f^* \le G_* r_k + \frac{L}{2}r_k^2$ ($G_* = \max_{i \in I^*} \|f_i'(x^*)\|$) yields the $\mathcal{O}(\ln\ln(1/\varepsilon))$ local iteration complexity.
\end{proof}

\begin{remark}[On the hypotheses of part~2]
The conditions $\mu_k \ge c_0\Delta_k^{-1/2}$ and $\mu_k|\tilde a_k| \to 0$ cannot hold simultaneously with superlinear convergence under the BFGS-mode rule $$\mu_{k+1} = \max\{1, c_\mu\langle H_k g_k, g_k\rangle^{-1/2}\}.$$ Indeed, they give $|\bar a_k| = o(\Delta_k)$, so~\eqref{eq:cert_gap} applied to $[\bar a_k, g_k] \in C_1(x^k)$ yields $\|g_k\|^2 \ge m\Delta_k$ and hence $\mu_{k+1} \le c_\mu(\underline{\eta}\, m\Delta_k)^{-1/2}$; together with $\mu_{k+1} \ge c_0\Delta_{k+1}^{-1/2}$ this forces $\Delta_{k+1} \ge c\,\Delta_k$ for some $c > 0$. Hence the scaling $\mu_k \asymp \Delta_k^{-1/2}$ is incompatible with superlinear convergence, and part~2 takes summability of the iterate errors as a hypothesis, as in the classical Dennis--Mor\'e theory~\cite[Thm.~6.6]{NocedalWright2006}. Moreover, the active-curvature acceptance condition on $d_k^\top \nabla^2 f_i(x^k) d_k$ acts as the counterpart of the Maratos condition for the exact objective $f$: no penalty parameter is required, while unit-step acceptance holds whenever no active component curves much more strongly than the Lagrangian along $d_k$.
\end{remark}

\begin{corollary}[Spectral Bounds and Global Convergence for L-BFGS]\label{cor:lbfgs_bounds}
Let each $f_i$, $i \in I$, be $m$-strongly convex and $L$-smooth, $0 < m \le L$, let $H_0 \in \mathbb{S}^n_{++}$, and let $\{H_k\}_{k \ge 1}$ be generated by the two-loop L-BFGS recursion with memory $m_{\mathrm{mem}} \ge 1$ applied to the frozen-weight secant pairs~\eqref{eq:frozen_secant} and initial scaling $\gamma_k^{\mathrm{L}} I_n$, $\gamma_k^{\mathrm{L}} = \langle s_{k-1}, y_{k-1}\rangle / \|y_{k-1}\|^2$. Then there exist constants $0 < \underline{\eta} \le \overline{\eta} < \infty$, depending only on $n$, $m$, $L$, $m_{\mathrm{mem}}$, and $H_0$, such that $\underline{\eta} I_n \preceq H_k \preceq \overline{\eta} I_n$ for all $k \ge 0$. Consequently, the conclusion of Theorem~\ref{thm:vm_conv}(1) holds in L-BFGS mode; its proof uses only strong convexity, smoothness, and the above spectral bounds.
\end{corollary}

\begin{proof}
Write $B_k = H_k^{-1}$ and $N := \max\{\operatorname{tr}(H_0^{-1}),\, (n + m_{\mathrm{mem}})L\}$. By Lemma~\ref{lem:secant_pos} (equation~\eqref{eq:secant_bounds}), every stored frozen-weight pair $(s, y)$ satisfies $\langle y, s \rangle \ge m\|s\|^2 > 0$ and $\|y\|^2 \le L \langle y, s \rangle$. Hence $(\gamma_k^{\mathrm{L}})^{-1} = \|y_{k-1}\|^2 / \langle y_{k-1}, s_{k-1}\rangle \le L$, while $\langle y_{k-1}, s_{k-1}\rangle \le \|y_{k-1}\|\|s_{k-1}\|$ gives $\|y_{k-1}\| \ge m\|s_{k-1}\|$ and thus $(\gamma_k^{\mathrm{L}})^{-1} \ge m$; therefore $m I_n \preceq (\gamma_k^{\mathrm{L}})^{-1} I_n \preceq L I_n$ for all $k \ge 1$.

For $k = 0$, $B_0 = H_0^{-1} \succ 0$ is fixed. For each $k \ge 1$, $B_k$ is obtained from $B_k^{(0)} = (\gamma_k^{\mathrm{L}})^{-1} I_n$ by applying at most $p \le m_{\mathrm{mem}}$ direct rank-2 BFGS updates $B^+ = B - \frac{Bss^\top B}{s^\top Bs} + \frac{yy^\top}{\langle y, s\rangle}$. Since $\operatorname{tr}(B^+) = \operatorname{tr}(B) - \frac{\|Bs\|^2}{s^\top Bs} + \frac{\|y\|^2}{\langle y, s\rangle} \le \operatorname{tr}(B) + L$, induction gives $\operatorname{tr}(B_k) \le nL + m_{\mathrm{mem}}L \le N$, whence $\lambda_{\max}(B_k) \le N$ and $H_k \succeq N^{-1} I_n$. Moreover, each rank-2 update preserves positive definiteness and satisfies
\[
\det(B^+) = \det(B)\,\frac{\langle y, s\rangle}{s^\top Bs} \ge \det(B)\,\frac{m\|s\|^2}{N\|s\|^2} = \frac{m}{N}\det(B).
\]
Consequently, $\det(B_k) \ge \det(B_k^{(0)})(m/N)^p \ge m^n (m/N)^{m_{\mathrm{mem}}}$. Since all eigenvalues of $B_k \succ 0$ lie in $(0, N]$, we obtain
\[
\lambda_{\min}(B_k) \ge \frac{\det(B_k)}{\lambda_{\max}(B_k)^{n-1}} \ge \frac{m^n (m/N)^{m_{\mathrm{mem}}}}{N^{n-1}} =: b_{\min} > 0,
\]
and hence $H_k \preceq \overline{\eta} I_n$ with $\overline{\eta} := \max\{\lambda_{\max}(H_0),\, b_{\min}^{-1}\}$. Applying Theorem~\ref{thm:vm_conv}(1) yields $\lim_{k \to \infty}\|x^k - x^*\| = 0$.
\end{proof}

\section{Per-Iteration Complexity and Numerical Experiments}\label{sec:experiments}

\subsection{Per-Iteration Arithmetic Cost, FLOPs Model, and Reproducibility Protocol}

At each iteration $k$ of Algorithm~\ref{alg:vm_shdd}, computing the search direction $d_k = -H_k V_k \lambda^{(k)}$ requires forming the $s \times s$ Gram matrix $\tilde{G}_k = \mu_k^2 a_k a_k^\top + V_k^\top H_k V_k$ and solving the convex simplex quadratic program~\eqref{eq:qn_qp}. To enable hardware-independent comparisons alongside iteration counts and wall-clock runtime, we report model-based estimates of dominant floating-point operations (FLOPs), accounting separately for component-oracle evaluations ($C_{\mathrm{oracle}}$), matrix-vector operations, simplex QP solves ($\approx 15s^3$ nominal operations), line-search evaluations, and inner Newton steps:
\begin{itemize}
    \item \textbf{Dense BFGS mode ($n \lesssim 10^3$):} Storing $H_k \in \mathbb{R}^{n \times n}$, forming $W_k = H_k V_k \in \mathbb{R}^{n \times s}$ ($2sn^2$ FLOPs), computing the symmetric Gram product $V_k^\top W_k$ ($s^2 n$ FLOPs), solving the $s$-dimensional simplex QP ($\approx 15s^3$ FLOPs), and executing the rank-2 BFGS update ($6n^2$ FLOPs) require $(2s + 6)n^2 + s^2 n + \mathcal{O}(s^3)$ FLOPs per iteration beyond the first-order oracle cost $C_{\mathrm{oracle}}$.
        \item \textbf{Limited-memory L-BFGS mode ($n \gtrsim 10^3$):} Maintaining only the $m_{\mathrm{mem}}$ most recent frozen-weight secant pairs $\{(s_j, y_j)\}_{j=k-m_{\mathrm{mem}}}^{k-1}$, each column $H_k v_i$ ($i = 1, \dots, s$) of $W_k$ is computed via the two-loop L-BFGS recursion~\cite[Algorithm~7.4]{NocedalWright2006} with initial scaling $\gamma_k^{\mathrm{L}} = \langle s_{k-1}, y_{k-1} \rangle / \|y_{k-1}\|^2$ ($4 m_{\mathrm{mem}} n$ FLOPs per column). This reduces per-iteration linear algebra cost to $(4 s m_{\mathrm{mem}} + s^2)n + \mathcal{O}(s^3)$ FLOPs and $\mathcal{O}(m_{\mathrm{mem}} n)$ memory without ever forming an $n \times n$ matrix.
         \item \textbf{Newton mode:} Theorem~\ref{thm:vm_conv}(3) analyzes the single-pass lagged update $$H_k = \left(\sum_{i \in I}\lambda_i^{(k-1)}\nabla^2 f_i(x^k)\right)^{-1}.$$ In our practical benchmark implementation, to tighten the multiplier-Hessian coupling on early iterations starting from $\lambda^{(k,0)} = \lambda^{(k-1)}$, we execute $3$ inner fixed-point updates ($p = 0, 1, 2$): $H_{k,p} = \big(\sum_{i \in I}\lambda_i^{(k,p)}\nabla^2 f_i(x^k)\big)^{-1}$ followed by solving~\eqref{eq:qn_qp} with $H_k = H_{k,p}$ to obtain $\lambda^{(k,p+1)}$, and set $H_k = H_{k,2}$, $\lambda^{(k)} = \lambda^{(k,3)}$ ($\approx 3\big[(3s + \frac{1}{3}n)n^2 + s^2 n + 15s^3\big]$ FLOPs per outer step beyond $C_{\mathrm{oracle}}$, evaluated at the exact median iteration count $16$ in Benchmark~1).
        \item \textbf{First-order baselines:} Euclidean hypodifferential methods (Restarted SHDD, AS-HDD) and Prox-Linear ($1/L$) require $s^2 n + 15s^3$ nominal FLOPs per iteration beyond $C_{\mathrm{oracle}}$ (evaluated at exact half-integer medians $47.5$ and $71.5$ in Benchmark~1), whereas black-box Nonsmooth BFGS requires $8n^2$ FLOPs per step plus a nominal factor of $1.3\,C_{\mathrm{oracle}}$ oracle evaluations per step to account for Wolfe line-search trials (backtracking trials of QN-HDD are omitted from the analytical FLOP count).
\end{itemize}

\paragraph{Implementation, Hardware, and Algorithmic Parameters.}
All experiments were performed in MATLAB (IEEE 754 double precision) on a desktop workstation equipped with an Intel Core i5-3450 CPU (3.10\,GHz) and 24\,GB DDR3 RAM, using \texttt{quadprog} (interior-point-convex solver with optimality and step tolerances $10^{-15}$) for all simplex QP subproblems (with a $10^{-14} I_s$ diagonal regularization of the Gram matrix). In the experiments, runs terminate on the true optimality gap $f(x^k) - f^*$ (QN-HDD also on $\sqrt{\theta_k}$); $\mu_k$ is capped at $10^7$; BFGS/L-BFGS updates are skipped whenever $\langle y_k, s_k \rangle \le 100\,\epsilon_{\mathrm{mach}} \|s_k\| \|y_k\|$; the first Newton outer step starts from uniform weights; restart checks of Restarted SHDD are counted as iterations; and in Benchmark~3 the reference value $f^*$ is computed independently from the epigraphic convex QP.
Our theoretical analysis is developed for strongly convex components ($m > 0$), the standard model class in which frozen-weight secant pairs satisfy $\langle y_k, s_k \rangle \ge m\|s_k\|^2 > 0$. As is customary in quasi-Newton analysis, we also test QN-HDD beyond this model class on merely convex rank-one components ($m = 0$) in Benchmark~5 using the curvature safeguard above, without claiming global convergence guarantees there. Across Benchmarks~1--3 and~5, we compare against unconstrained, penalty-free methods relying on component oracles and $s$-dimensional simplex subproblems (or full-space quasi-Newton updates); in Benchmark~4 ($n = 1000, s = 10$), we additionally benchmark against standard epigraphic SQP~\cite{Han1981, MurrayOverton1980} to evaluate high-dimensional scaling. All competing methods use fixed, problem-independent hyperparameters across every benchmark:
\begin{itemize}
              \item \textbf{QN-HDD (Algorithm~\ref{alg:vm_shdd}):} $H_0 = I_n$, $\mu_0 = 1$, Armijo parameter $c_1 = 10^{-4}$, backtracking factor $\beta = 0.5$, scaling constant $c_\mu = \sqrt{3}$ in BFGS/L-BFGS modes ($m_{\mathrm{mem}} = 10$ for L-BFGS), and $\mu_{k+1} = \max\{1, c_{\mathrm{N}} \|g_k\|^{-2}\}$ with $c_{\mathrm{N}} = 0.05$ in Newton mode.
    \item \textbf{Restarted Scaled HDD (Algorithm~\ref{alg:restarted_hdd}):} Geometric schedule $\mu_j = 2^{j/2}$, threshold $\tau_j = m(\sqrt{1 + 2^{-j}} - 1)$, and stepsize $\alpha_t = \min\{(\mu_j^2 |\bar{a}_t|)^{-1}, 1/L\}$.
    \item \textbf{Adaptive Scaled HDD (AS-HDD):} Euclidean metric $H_k \equiv I_n$, $\mu_0 = 1$, with stepsize $\alpha_k = \min\{(\mu_k |\tilde{a}_k|)^{-1}, 1/L\}$, and $\mu_{k+1} = \max\{1, \sqrt{3}m / \|g_k\|\}$.
    \item \textbf{Prox-Linear / Pshenichnyi--Pironneau--Polak ($1/L$):} Step $x^{k+1} = x^k - \frac{1}{L} V_k \lambda^{(k)}$ with $\lambda^{(k)} \in \arg\min_{\lambda \in \mathcal{S}_s} \big\{\frac{1}{2L}\|V_k \lambda\|^2 - a_k^\top \lambda\big\}$.
    \item \textbf{Black-Box Nonsmooth BFGS (Lewis--Overton~\cite{LewisOverton2013}):} Single active subgradient oracle $g_k = f_{i_k}'(x^k)$ ($i_k \in \arg\max_{i \in I} f_i(x^k)$), $H_0 = I_n$, and weak Wolfe bisection/expansion line search with $c_1 = 10^{-4}$, $c_2 = 0.9$ (up to $50$ bracket steps per iteration).
    \item \textbf{Nesterov $\mathrm{LogSumExp}$ Smoothing~\cite{Nesterov2005}:} Accelerated gradient descent for strongly convex functions applied to $f_\tau(x) = \tau \ln \sum_{i=1}^s \exp(f_i(x)/\tau)$ with smoothness constant $L_\tau = L + \max_{i}\|r_i\|^2/\tau$ and momentum $\beta_{\mathrm{N}} = \frac{1 - \sqrt{m/L_\tau}}{1 + \sqrt{m/L_\tau}}$, evaluated on the true nonsmooth objective residual $f(x^k) - f^*$.
        \item \textbf{Epigraphic SQP (\texttt{fmincon}):} MATLAB's \texttt{fmincon} (\texttt{Algorithm='sqp'}) applied to the smooth epigraph formulation $\min_{x \in \mathbb{R}^n, t \in \mathbb{R}} t$ subject to $f_i(x) - t \le 0$ ($i \in I$) with exact analytical objective and constraint gradients, optimality tolerance $10^{-9}$, constraint tolerance $10^{-10}$, and a budget of $500$ outer iterations.

\end{itemize}

\subsection{Benchmark 1: Ill-Conditioned Strongly Convex Minimax ($n = 20, s = 6$)}\label{sec:benchmark1}

\paragraph{Problem Construction.}
We generate $20$ independent instances in MATLAB with fixed seed \texttt{rng(42)} of minimizing $f(x) = \max_{i \in \{1, \dots, 6\}} \big(\frac{1}{2}\langle A_i x, x \rangle + \langle b_i, x \rangle + c_i\big)$ in dimension $n = 20$ with condition number $L/m = 40$ ($m = 1$, $L = 40$). For each $i \in \{1, \dots, 6\}$, $A_i = Q_i \Lambda_i Q_i^\top$, where $Q_i \in \mathbb{R}^{20 \times 20}$ is the orthogonal factor from the QR decomposition of an i.i.d.\ $\mathcal{N}(0, 1)$ matrix and $\Lambda_i = \operatorname{diag}(\lambda_{i,1}, \dots, \lambda_{i,20})$ has eigenvalues linearly spaced in $[1, 40]$. The unique minimizer is prescribed at $x^* = (1, \dots, 1)^\top$ with $f^* = 5.0$ and $3$ active components ($f_1(x^*) = f_2(x^*) = f_3(x^*) = 5.0$): $g_1^*, g_2^* \sim \mathcal{N}(0, I_{20})$ are drawn independently and $g_3^* = -(1.2 g_1^* + 0.8 g_2^*)$, satisfying strict complementarity with multipliers $\lambda^* = (2/5, 4/15, 1/3, 0, 0, 0)^\top$. For the three inactive components, $f_4(x^*) = 3.5$, $f_5(x^*) = 1.75$, $f_6(x^*) = 0.0$ with $g_4^*, g_5^*, g_6^* \sim \mathcal{N}(0, 4I_{20})$, and $b_i = g_i^* - A_i x^*$, $c_i = f_i(x^*) - \frac{1}{2}\langle A_i x^*, x^* \rangle - \langle b_i, x^* \rangle$. All runs start from $x^0 = x^* + 2.5(\cos 1, \cos 2, \dots, \cos 20)^\top$ with a budget of $2500$ iterations ($C_{\mathrm{oracle}} = 2sn^2 = 4800$ FLOPs/step).

\begin{table}[htbp]
\centering
\small
\caption{Benchmark~1 ($n = 20$, $s = 6$, $m = 1$, $L = 40$): median iterations and interquartile ranges ($[25\%, 75\%]$) over $20$ random trials, together with median total FLOPs (in MFLOPs) to reach $\varepsilon = 10^{-10}$.}
\label{tab:bench1}
\begin{tabular}{lcccc}
\toprule
\textbf{Algorithm} & $\varepsilon = 10^{-3}$ & $\varepsilon = 10^{-6}$ & $\varepsilon = 10^{-10}$ & \textbf{\shortstack{MFLOPs \\ ($\varepsilon = 10^{-10}$)}} \\
\midrule
Restarted SHDD (Alg.~\ref{alg:restarted_hdd}) & $1270$ ($[1253, 1276]$) & $>2500$ ($0/20$) & $>2500$ ($0/20$) & $>21.9$ \\
Prox-Linear ($1/L$) & $18$ ($[16, 18]$) & $30$ ($[28, 32]$) & $48$ ($[45, 52]$) & $\mathbf{0.416}$ \\
AS-HDD (Euclidean) & $43$ ($[40, 46]$) & $54$ ($[50, 61]$) & $72$ ($[67, 80]$) & $0.626$ \\
Nonsmooth BFGS (LO) & $46$ ($[43, 53]$) & $66$ ($[64, 77]$) & $100$ ($[90, 132]$) & $0.944$ \\
QN-HDD (Alg.~\ref{alg:vm_shdd}, BFGS) & $28$ ($[28, 29]$) & $30$ ($[30, 32]$) & $34$ ($[33, 35]$) & $0.543$ \\
QN-HDD (Alg.~\ref{alg:vm_shdd}, Newton) & $12$ ($[11, 14]$) & $14$ ($[12, 18]$) & $\mathbf{16}$ ($\mathbf{[15, 18]}$) & $0.740$ \\
\bottomrule
\end{tabular}
\end{table}

\begin{figure}[h]
\centering
\includegraphics[width=0.72\textwidth]{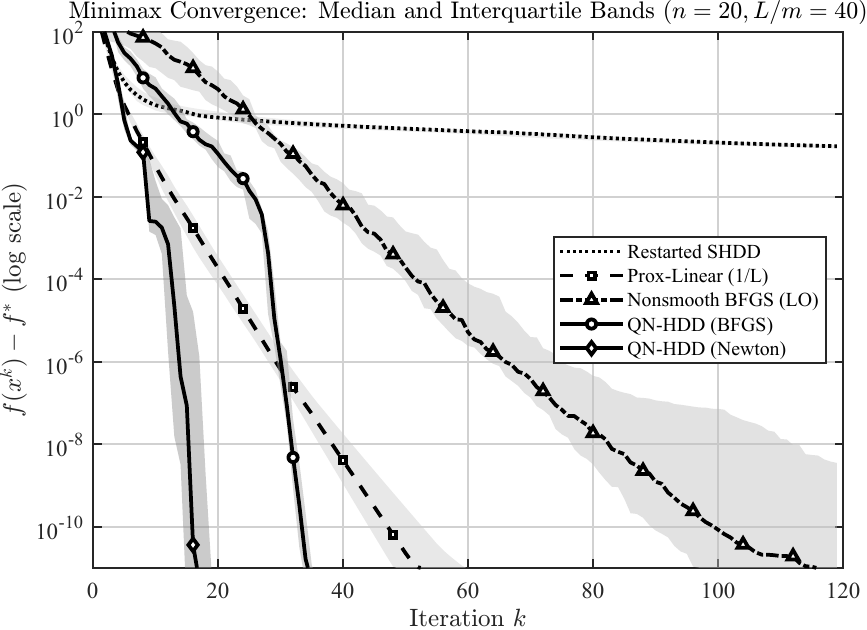}
\caption{Benchmark~1 ($n = 20, s = 6, L/m = 40$): median optimality gap $f(x^k) - f^*$ and interquartile ($25\%$--$75\%$) bands across $20$ trials (AS-HDD is omitted from the plot for visual clarity).}
\label{fig:bench1}
\end{figure}

Table~\ref{tab:bench1} and Figure~\ref{fig:bench1} illustrate the numerical behavior across all theoretical regimes:
\begin{itemize}
          \item \textbf{Conditioning threshold of Euclidean restarting:} Restarted SHDD converges steadily down to $\varepsilon = 10^{-3}$ ($1270$ iterations) without knowing $f^*$, advancing well past the theoretical linear-regime threshold $\varepsilon = m^2/L = 0.025$ of Theorem~\ref{thm:restarted_hdd} ($m = 1, L = 40$) before the Euclidean smoothness cap stalls further epochs.
    \item \textbf{Linear vs.\ superlinear/quadratic convergence:} Both Prox-Linear ($1/L$) and black-box Nonsmooth BFGS exhibit strictly linear log-residual decay ($48$ and $100$ median iterations to $10^{-10}$, respectively, with wide dispersion for Nonsmooth BFGS across kinks). As the inactive multiplier weights become small around $k \approx 24$, its curve bends sharply downward into the superlinear regime, advancing from $10^{-3}$ to $10^{-10}$ in just $6$ additional iterations ($34$ total, requiring $0.543$\,MFLOPs---$42\%$ fewer operations than Nonsmooth BFGS and $13\%$ fewer than AS-HDD), whereas QN-HDD (Newton) converges quadratically within $16$ median iterations ($0.740$\,MFLOPs).
\end{itemize}

\subsection{Benchmark 2: Skewed Nonsmooth Kink Geometry in $\mathbb{R}^2$}

\paragraph{Problem Construction.}
To visualize how frozen-weight secant pairs eliminate kink-induced curvature corruption (cf.\ the nonsmooth BFGS pathology analyzed in~\cite{Lai2026}), we test a skewed V-shaped strongly convex minimax problem in $\mathbb{R}^2$ featuring strong transverse curvature asymmetry across the kink line $x_2 = 0$:
\[
f(x) = \max_{i \in \{1, 2, 3\}} \left(\frac{1}{2}\langle A_i x, x \rangle + \langle b_i, x \rangle + \zeta_i\right),
\]
where $A_1 = \big(\begin{smallmatrix} 2 & 4 \\ 4 & 120 \end{smallmatrix}\big)$, $b_1 = (1.5, 12)^\top$, $\zeta_1 = 0$; $A_2 = \big(\begin{smallmatrix} 2 & -4 \\ -4 & 120 \end{smallmatrix}\big)$, $b_2 = (1.5, -12)^\top$, $\zeta_2 = 0$; and $A_3 = \big(\begin{smallmatrix} 4 & 0.5 \\ 0.5 & 20 \end{smallmatrix}\big)$, $b_3 = (-2, 0.5)^\top$, $\zeta_3 = -0.35$.
Solving $f_1(x_1, 0) = f_2(x_1, 0) = f_3(x_1, 0)$ yields the exact analytical minimizer $x^* = \big(\frac{3.5 - \sqrt{13.65}}{2},\, 0\big)^\top \approx (-0.097295320191,\, 0)^\top$ with $f^* \approx -0.136476600955583$ and strictly positive KKT multipliers $\lambda^* \approx (0.3165, 0.3302, 0.3533)^\top$. All runs start from $x^0 = (1.4, 0.06)^\top$ near the kink.

\begin{figure}[h]
\centering
\includegraphics[width=0.9\textwidth]{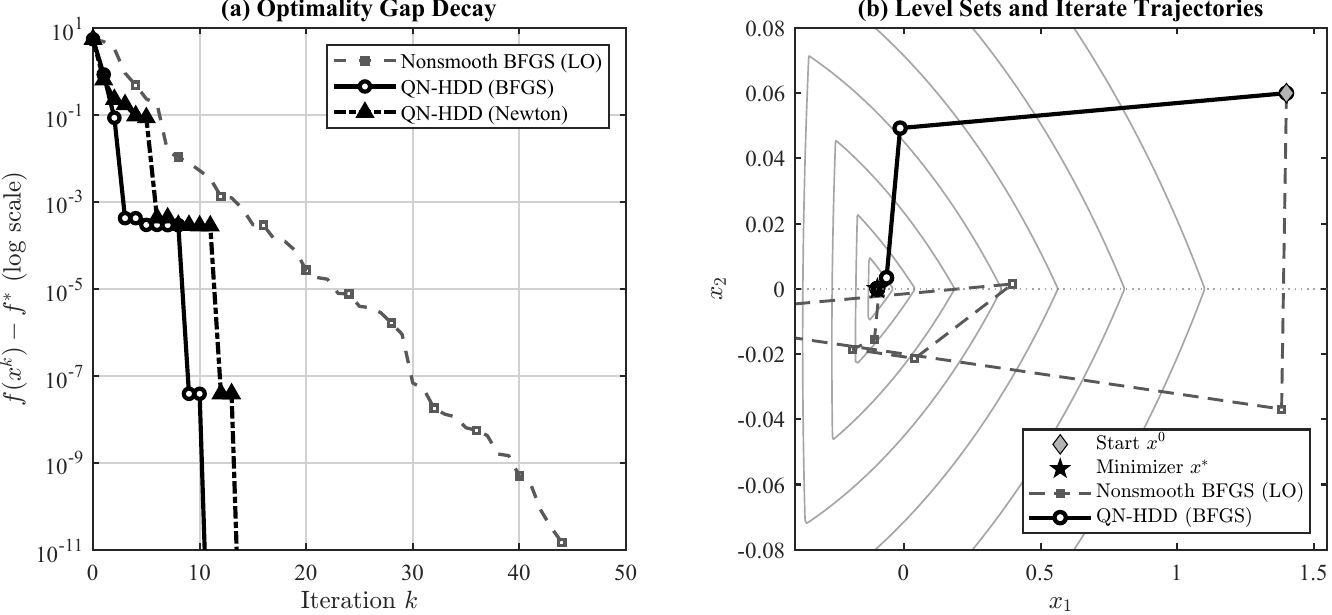}
\caption{Benchmark~2 (skewed nonsmooth kink in $\mathbb{R}^2$): (a) optimality gap decay; (b) level sets of $f(x)$ and iterate trajectories across the kink $x_2 = 0$.}
\label{fig:bench2}
\end{figure}

Figure~\ref{fig:bench2} illustrates the geometric contrast between black-box and hypodifferential secant updates: black-box Nonsmooth BFGS zig-zags repeatedly across the kink $x_2 = 0$ because subgradient jumps corrupt its secant updates, requiring $45$ iterations to reach the stopping tolerance $10^{-11}$ ($42$ iterations to reach $10^{-10}$). Conversely, QN-HDD (BFGS) projects onto the scaled hypodifferential, snaps onto the active crease, and converges to machine precision in $11$ iterations ($14$ iterations in Newton mode).

\subsection{Benchmark 3: Anisotropic Regularized Chebyshev Regression ($n = 100, s = 60$)}

\paragraph{Problem Construction.}
We next evaluate $\ell_2$-anisotropically regularized Chebyshev ($\ell_\infty$) regression over $20$ random trials (\texttt{rng(123)}):
\[
\min_{x \in \mathbb{R}^n} \left\{ \|Ax - b\|_\infty + \frac{1}{2}\langle Q_{\mathrm{reg}} x, x \rangle \right\} = \min_{x \in \mathbb{R}^n} \max_{i \in \{1, \dots, 2q\}} f_i(x),
\]
with $n = 100$, $q = 30$ ($s = 60$), and quadratic components $f_{2j-1}(x) = \langle r_j, x \rangle - b_j + \frac{1}{2}\langle Q_{\mathrm{reg}} x, x \rangle$ and $f_{2j}(x) = -\langle r_j, x \rangle + b_j + \frac{1}{2}\langle Q_{\mathrm{reg}} x, x \rangle$ ($j = 1, \dots, 30$), where $r_j^\top$ denotes the $j$-th row of $A$. In each trial, $A = U \Sigma V^\top$ is generated from random orthonormal factors $U \in \mathbb{R}^{30 \times 30}$ and $V \in \mathbb{R}^{100 \times 30}$ (via \texttt{qr}) and singular values linearly spaced in $[0.2, 5.0]$; observations are $b = A x_{\mathrm{true}} + \xi$ with $x_{\mathrm{true}} \sim \mathcal{N}(0, n^{-1}I_{100})$ and uniform noise $\xi_j \sim \mathcal{U}[-0.25, 0.25]$. The ill-conditioned regularizer $Q_{\mathrm{reg}} = Q_{\mathrm{orth}} \operatorname{diag}(1, \dots, 50) Q_{\mathrm{orth}}^\top$ ($m = 1$, $L = 50$, $L/m = 50$) is constructed from a random orthogonal matrix $Q_{\mathrm{orth}} \in \mathbb{R}^{100 \times 100}$. All runs start from $x^0 = 0_{100}$ with a budget of $1000$ iterations.

\begin{table}[htbp]
\centering
\small
\caption{Benchmark~3 ($n = 100$, $q = 30$, $s = 60$, $L/m = 50$): median iterations and interquartile ranges ($[25\%, 75\%]$) over $20$ random trials on anisotropic regularized Chebyshev regression.}
\label{tab:bench3}
\begin{tabular}{lcccc}
\toprule
\textbf{Algorithm} & $\varepsilon = 10^{-1}$ & $\varepsilon = 10^{-3}$ & $\varepsilon = 10^{-6}$ & $\varepsilon = 10^{-9}$ \\
\midrule
Prox-Linear ($1/L$) & $\mathbf{1}$ ($\mathbf{[1, 2]}$) & $46$ ($[32, 52]$) & $162$ ($[153, 177]$) & $294$ ($[269, 324]$) \\
Nesterov Smoothing ($\tau = 10^{-2}$) & $7$ ($[4, 10]$) & $>1000$ ($0/20$) & $>1000$ ($0/20$) & $>1000$ ($0/20$) \\
Nesterov Smoothing ($\tau = 10^{-4}$) & $76$ ($[51, 92]$) & $834$ ($19/20$) & $>1000$ ($0/20$) & $>1000$ ($0/20$) \\
AS-HDD (Euclidean) & $10$ ($[4, 12]$) & $80$ ($[66, 90]$) & $198$ ($[185, 220]$) & $330$ ($[304, 363]$) \\
QN-HDD (Alg.~\ref{alg:vm_shdd}, BFGS) & $4$ ($[2, 5]$) & $\mathbf{36}$ ($\mathbf{[33, 42]}$) & $\mathbf{88}$ ($\mathbf{[82, 90]}$) & $\mathbf{113}$ ($\mathbf{[108, 117]}$) \\
\bottomrule
\end{tabular}
\end{table}

\begin{figure}[h]
\centering
\includegraphics[width=0.72\textwidth]{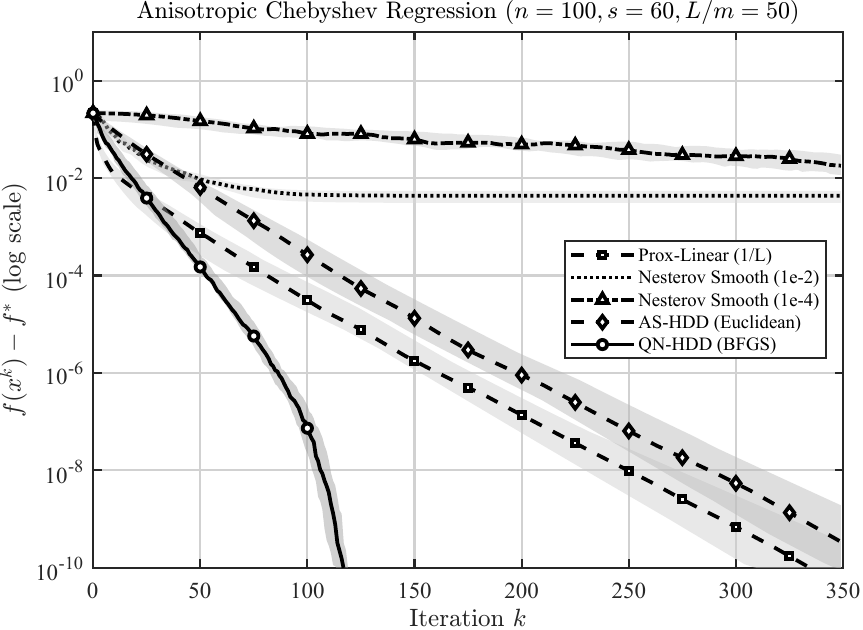}
\caption{Benchmark~3 ($n = 100, s = 60, L/m = 50$): median optimality gap $f(x^k) - f^*$ and interquartile ($25\%$--$75\%$) bands on anisotropic regularized Chebyshev regression.}
\label{fig:bench3}
\end{figure}

As shown in Table~\ref{tab:bench3} and Figure~\ref{fig:bench3}, Nesterov's smoothing either stalls at an irreducible bias floor ($\tau = 10^{-2}$) or suffers from severe Lipschitz constant inflation ($\tau = 10^{-4}$), failing to reach $10^{-6}$ within $1000$ iterations. First-order Prox-Linear ($1/L$) and AS-HDD exhibit linear convergence governed by $L/m = 50$ ($294$ and $330$ median iterations to $10^{-9}$), whereas QN-HDD (BFGS) outperforms all competitors across every tolerance from $10^{-3}$ to $10^{-9}$, reaching $10^{-9}$ in $113$ median iterations.

\subsection{Benchmark 4: High-Dimensional Limited-Memory L-BFGS ($n = 1000, s = 10$)}

\paragraph{Problem Construction.}
Finally, we evaluate scalability, total FLOPs, and wall-clock runtime on a high-dimensional ill-conditioned minimax instance (\texttt{rng(77)}) with $n = 1000$, $s = 10$, $m = 1$, and $L = 100$ ($L/m = 100$), where $L$ is an a priori upper bound on $\lambda_{\max}(A_i)$. Each component Hessian has the diagonal-plus-rank-one structure $A_i = D_i + u_i u_i^\top$, where $D_i = \operatorname{diag}(d_{i,1}, \dots, d_{i,1000})$ has entries linearly spaced in $[1, 80]$ and $u_i = \sqrt{20}\,\tilde{u}_i / \|\tilde{u}_i\|$ with $\tilde{u}_i \sim \mathcal{N}(0, I_{1000})$, enabling exact $\mathcal{O}(n)$ matrix-vector products ($C_{\mathrm{oracle}} = 6sn = 60{,}000$ FLOPs/step). At the unique minimizer $x^* = (1, \dots, 1)^\top$ ($f^* = 5.0$), $4$ components are active with $g_1^*, g_2^*, g_3^* \sim \mathcal{N}(0, n^{-1}I_{1000})$ and $g_4^* = -(g_1^* + g_2^* + g_3^*)$, while the $6$ inactive components have optimal values linearly spaced in $[0.5, 3.5]$ and $g_5^*, \dots, g_{10}^* \sim \mathcal{N}(0, n^{-1}I_{1000})$. All runs start from $x^0 = x^* + 2.0(\sin 1, \sin 2, \dots, \sin 1000)^\top$ with target accuracy $f(x^k) - f^* \le 10^{-8}$.

\begin{table}[htbp]
\centering
\small
\caption{Benchmark~4 ($n = 1000$, $s = 10$, $L/m = 100$): iteration counts, total arithmetic cost (in MFLOPs), and wall-clock runtime to reach $f(x^k) - f^* \le 10^{-8}$.}
\label{tab:bench4}
\begin{tabular}{lcccc}
\toprule
\textbf{Algorithm} & \textbf{Iterations} & \textbf{\shortstack{Total FLOPs \\ (MFLOPs)}} & \textbf{\shortstack{Wall-Clock \\ Time (s)}} & \textbf{\shortstack{Final \\ Gap}} \\
\midrule
Prox-Linear ($1/L$) & $903$ & $158.03$ & $1.410$ & $9.90 \times 10^{-9}$ \\
AS-HDD (Euclidean) & $957$ & $167.47$ & $1.436$ & $1.00 \times 10^{-8}$ \\
Epigraphic SQP (\texttt{fmincon}) & $500^{\dagger}$ & ---$^*$ & $60.570$ & $7.48 \times 10^{-9}$ \\
QN-HDD (Alg.~\ref{alg:vm_shdd}, L-BFGS, $m_{\mathrm{mem}} = 10$) & $\mathbf{62}$ & $\mathbf{35.65}$ & $\mathbf{0.138}$ & $\mathbf{8.17 \times 10^{-9}}$ \\
\bottomrule
\end{tabular}
\vspace{4pt}
\parbox{0.92\textwidth}{\footnotesize $^*$Internal active-set QP subproblem FLOPs inside \texttt{fmincon} ($\mathcal{O}(n^3)$ dense linear algebra per step) are not directly instrumented. $^{\dagger}$Terminated at the $500$-iteration budget.}
\end{table}

\begin{figure}[h]
\centering
\includegraphics[width=0.9\textwidth]{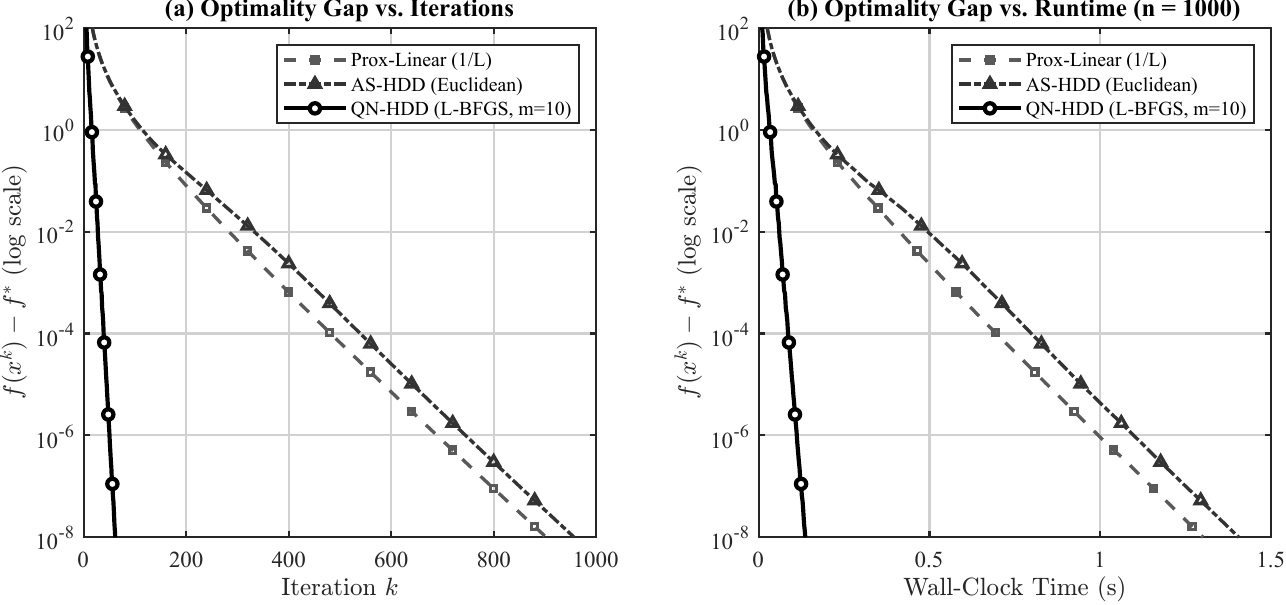}
\caption{Benchmark~4 ($n = 1000, s = 10, L/m = 100$): optimality gap decay against (a) iteration count and (b) wall-clock runtime.}
\label{fig:bench4}
\end{figure}

Table~\ref{tab:bench4} and Figure~\ref{fig:bench4} (using per-iteration wall-clock timestamps and median runtime over $5$ runs after warm-up) confirm that limited-memory preconditioning scales effectively to high dimensions across every efficiency metric: QN-HDD (L-BFGS, $m_{\mathrm{mem}} = 10$) reduces outer iterations by over $14.5\times$ ($62$ vs.\ $903$), total arithmetic cost by over $4.4\times$ ($35.65$\,MFLOPs vs.\ $158.03$\,MFLOPs), and wall-clock runtime by over $10.2\times$ ($0.138$\,s vs.\ $1.410$\,s) relative to Prox-Linear ($1/L$), while outperforming Euclidean AS-HDD by $15.4\times$ in iterations ($62$ vs.\ $957$), $4.7\times$ in FLOPs, and $10.4\times$ in wall-clock time. Moreover, epigraphic SQP (\texttt{fmincon}) reaches its $500$-iteration budget in $60.570$\,s ($\approx 121.1$\,ms per step due to dense $(n{+}1)$-dimensional constrained QP subproblems), whereas matrix-free QN-HDD (L-BFGS) solves only $10$-dimensional simplex subproblems at $\approx 2.23$\,ms per step---a $54\times$ reduction in per-iteration runtime cost.

\subsection{Benchmark 5: Beyond Strong Convexity --- Minimax Runge Approximation ($m = 0$)}

\paragraph{Problem Construction.}
To illustrate behavior outside the strongly convex model class, we consider uniform polynomial approximation of the Runge function $g(t) = 1/(1 + 25t^2)$ on $[-1, 1]$ using a degree-$8$ polynomial $p_c(t) = \sum_{j=0}^{8} c_j T_j(t)$ expanded in the Chebyshev basis ($n = 9$) across $s = 60$ equally spaced grid points $t_i \in [-1, 1]$:
\[
\min_{c \in \mathbb{R}^9} \max_{i \in \{1, \dots, 60\}} f_i(c), \qquad f_i(c) = \big(p_c(t_i) - g(t_i)\big)^2.
\]
Each component $f_i$ is convex with rank-one Hessian $2 a_i a_i^\top$, so $m = 0$ globally and Euclidean methods requiring $m > 0$ (Restarted SHDD and AS-HDD) are inapplicable. Nevertheless, by Chebyshev's alternation theorem, at least $n + 1 = 10$ alternating extremal grid points are active at the unique discrete minimax solution with a positive-definite Lagrangian Hessian. The exact minimax error $E^* \approx 0.0964329748$ ($f^* = (E^*)^2 \approx 9.2993 \times 10^{-3}$) is computed independently via linear programming (\texttt{linprog}), and all methods start from $c^0 = 0_9$.

\begin{figure}[h!]
\centering
\includegraphics[width=0.9\textwidth]{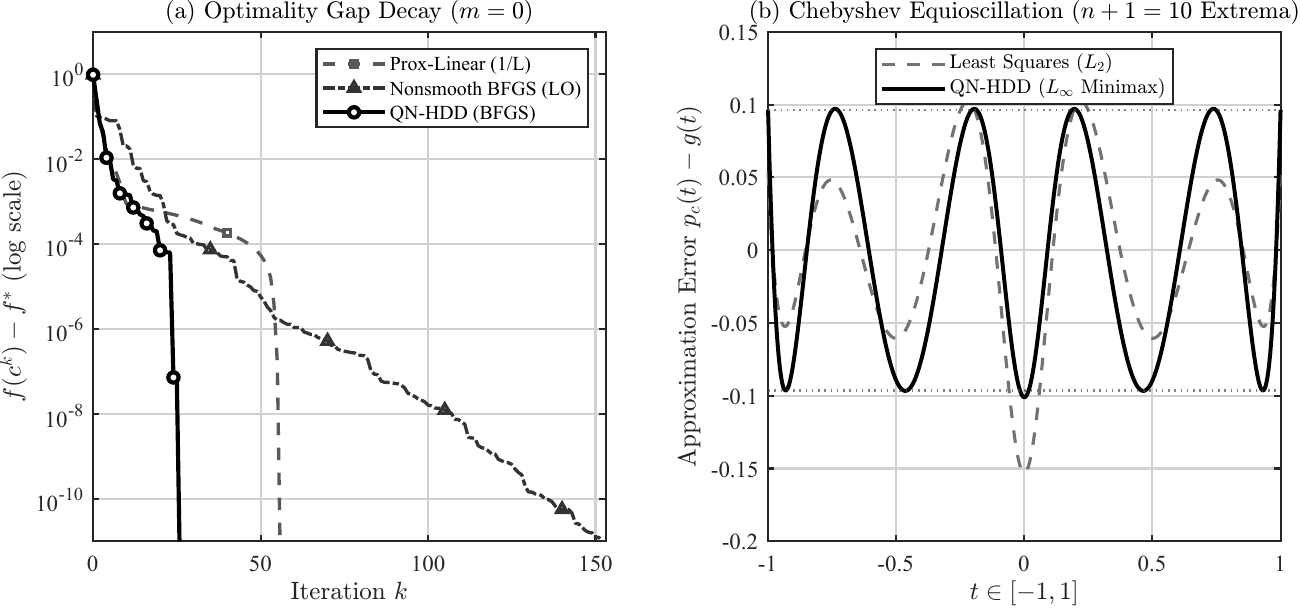}
\caption{Benchmark~5 (minimax polynomial approximation of the Runge function, $m = 0$, $n = 9$, $s = 60$): (a) optimality gap decay; (b) Chebyshev equioscillation error profile (at least $n + 1 = 10$ alternating extrema) vs.\ least-squares ($L_2$) approximation.}
\label{fig:bench5}
\end{figure}

As shown in Figure~\ref{fig:bench5}, QN-HDD (BFGS) requires no prior knowledge of $m$, transitions smoothly into superlinear convergence as the inactive multiplier weights vanish, and reaches $f(c^k) - f^* \le 10^{-10}$ in $26$ iterations (compared to $56$ iterations for Prox-Linear with $L = 2\max_i \|a_i\|^2$ and $135$ iterations for black-box Nonsmooth BFGS), recovering the classic Chebyshev equioscillation profile.

\section{Conclusion}\label{sec:conclusion}

In this paper, we addressed two central bottlenecks in strongly convex finite minimax optimization. First, we eliminated the reliance on the unknown optimal value $f^*$ in Euclidean scaled hypodifferential descent via a certified geometric restarting scheme, establishing $\mathcal{O}(\ln(1/\varepsilon))$ linear complexity down to the explicit conditioning threshold $\varepsilon \ge m^2 / L$ while pinpointing where the certified linear rate degrades thereafter. Second, to overcome ill-conditioning without prior problem parameters ($m$, $L$, or $f^*$), we introduced \emph{Quasi-Newton Hypodifferential Descent} (QN-HDD), which equips the lifted hypodifferential space $\mathbb{R} \times \mathbb{R}^n$ with a variable metric combining value-gap scaling $\mu_k$ and positive-definite inverse-Hessian approximations $H_k$.

By freezing the optimal simplex multipliers $\lambda^{(k)}$ from the hypodifferential projection to form secant pairs along the smooth Lagrangian surrogate $\mathcal{L}_k(x)$, QN-HDD cleanly decouples nonsmooth active-set transitions from smooth curvature estimation. This mechanism guarantees strict curvature positivity $\langle y_k, s_k \rangle \ge m \|s_k\|^2 > 0$ across arbitrary kinks, preventing the curvature degeneracy and kink-trapping pathologies of black-box nonsmooth BFGS without explicit $\mathcal{VU}$-space decomposition or penalty parameters. Under active-set regularity, strict complementarity, and trajectory conditions, we proved global Armijo convergence (for L-BFGS with spectral bounds guaranteed by Corollary~\ref{cor:lbfgs_bounds}), local superlinear convergence for dense BFGS updates with summable iterate errors via a perturbed Dennis--Mor\'e analysis, and local two-step quadratic convergence with $\mathcal{O}(\ln\ln(1/\varepsilon))$ complexity in the lagged exact Hessian regime, while verifying limited-memory L-BFGS acceleration numerically (its global convergence is covered by Corollary~\ref{cor:lbfgs_bounds}).

Extensive numerical experiments corroborate these theoretical guarantees across diverse problem structures:
\begin{itemize}
    \item On ill-conditioned minimax problems ($n = 20$, $L/m = 40$), QN-HDD transitions sharply into superlinear and quadratic convergence as the inactive multiplier weights vanish, reaching $10^{-10}$ accuracy in median $34$ iterations (BFGS) and $16$ iterations (Newton), compared to $48$ iterations for Prox-Linear ($1/L$) and $100$ iterations for black-box nonsmooth BFGS.
    \item On a skewed nonsmooth kink benchmark in $\mathbb{R}^2$, QN-HDD snaps onto the active crease and converges to $10^{-10}$ in $11$ iterations (vs.\ $42$ iterations for black-box nonsmooth BFGS), avoiding repeated zig-zagging across the kink.
    \item On anisotropic regularized Chebyshev regression ($n = 100$, $s = 60$, $L/m = 50$) and high-dimensional ill-conditioned minimax problems ($n = 1000$, $s = 10$, $L/m = 100$), QN-HDD outperforms first-order and smoothing baselines for accuracies $\varepsilon \le 10^{-3}$ --- in particular, its limited-memory L-BFGS variant ($m_{\mathrm{mem}} = 10$) reduces iteration count by over $14.5\times$ ($62$ vs.\ $903$), total arithmetic cost by over $4.4\times$ ($35.65$ vs.\ $158.03$\,MFLOPs), and wall-clock runtime by over $10.2\times$ ($0.138$\,s vs.\ $1.410$\,s) relative to Prox-Linear ($1/L$), while achieving $54\times$ lower per-iteration runtime cost than epigraphic SQP ($2.23$\,ms vs.\ $121.1$\,ms).
    \item Beyond the strongly convex model class, on minimax Chebyshev approximation of the Runge function ($m = 0$, $n = 9$, $s = 60$), QN-HDD (BFGS) converges to $10^{-10}$ in $26$ iterations (vs.\ $56$ for Prox-Linear and $135$ for black-box nonsmooth BFGS) without requiring any strong convexity modulus (no convergence guarantees are claimed in this setting).
\end{itemize}

Our analysis has limitations: the local superlinear and quadratic results rely on trajectory conditions, including a unit-step acceptance condition that plays the role of the Maratos condition, which a second-order correction could remove; limited-memory acceleration is supported numerically but not by a local rate theorem; and the comparison with epigraphic SQP is limited to a single high-dimensional benchmark. 

Overall, QN-HDD demonstrates that lifting variable-metric optimization into the scaled hypodifferential space yields a simple, penalty-free, unconstrained quasi-Newton scheme with $s$-dimensional simplex subproblems that avoids kink-induced curvature breakdown and scales effectively to high-dimensional minimax problems without prior knowledge of problem constants.

\section*{Disclosure on AI Use}
The author used Gemini (Google, December 2026) for English-language editing, text structuring, and auxiliary coding assistance for the numerical experiments, GPT (OpenAI, December 2026) for an iterative mathematical and editorial audit of the proofs and arguments, and Claude (Anthropic, December 2026) for a final consistency check of the text, proofs, and code. All mathematical statements, proofs, numerical simulations, and final conclusions were conceived, thoroughly verified and validated by the author. The author assumes responsibility for all content.

\bibliographystyle{plain}
\bibliography{references}

\end{document}